\documentclass[11pt,]{article}
\usepackage{mathrsfs}
\usepackage{amssymb,amsmath}
\usepackage{graphicx,epstopdf}
\usepackage{cases}
\usepackage{amsfonts}
\usepackage{color,xcolor,cite}
\usepackage{bm} 
\usepackage[left=2.0cm,right=2.0cm,top=2.0cm,bottom=2.0cm]{geometry}
\usepackage{booktabs}
\usepackage{tabularx}
\usepackage{array}
\usepackage{multirow}
\usepackage{makecell}
\usepackage{float}
\usepackage{enumitem}
\usepackage{soul}
\usepackage[normalem]{ulem}
\usepackage{mathtools}
\usepackage[thicklines]{cancel}
\usepackage[colorlinks=true,linkcolor=black,citecolor=black,urlcolor=black]{hyperref}

\newcolumntype{Y}{>{\centering\arraybackslash}X}

\numberwithin{equation}{section}
\newenvironment{proof}{{\noindent \it Proof.} }{\hfill $\square$ \par}

\newtheorem{proposition}{Proposition}[section]
\newtheorem{corollary}{Corollary}[section]

\newtheorem{lemma}{Lemma}[section]

\newtheorem{remark}{Remark}[section]

\definecolor{revisionblue}{RGB}{0,0,255}

\begin{document}

	\title{Optimal and non-optimal single-threshold dividend strategies for a threshold diffusion with a bounded dividend rate}
	
	\author{Zhongqin Gao$^{2}$, Yingqi Wang$^{3}$, Panyu Wu$^{1,}$\footnote{Corresponding author. 	E-mail: wupanyu@sdu.edu.cn}, Xiaowen Zhou$^{4}$  \\	
{\small $^1$ Zhongtai Securities Institute for Financial Studies, Shandong University, Jinan 250100, China}\\	
{\small $^2$ Department of Mathematics, Jiangxi University of Finance and Economics, Nanchang, China}\\
{\small $^3$ School of Mathematics, Shandong University, Jinan 250100, China}\\
{\small $^4$ Department of Mathematics, Concordia University, Montreal, QCH3G1M8, Canada}
\\		{\small (Emails: gaozhongqin@jxufe.edu.cn; 202412033@sdu.edu.cn; wupanyu@sdu.edu.cn; xiaowen.zhou@concordia.ca)}}
	\date{}
	\maketitle\noindent{}	
	{\bf Abstract:} We study the optimal dividend problem with a bounded payment rate for a threshold diffusion whose drift and volatility switch when the surplus crosses a fixed level $a>0$, so that the regime is selected endogenously by the surplus itself. We first derive in closed form the value function of every single-threshold strategy, treating the cases $b\le a$ and $b>a$ separately. Because the coefficients are discontinuous at $a$, the smooth-pasting equation $V_b'(b)=1$ may admit several positive solutions, and we establish explicit existence, uniqueness, multiplicity, and non-existence criteria for these candidate roots. Smooth pasting is, however, only a local first-order condition: a candidate root can fail to satisfy the global Hamilton--Jacobi--Bellman (HJB) equation and therefore need not be optimal. We thus supplement the root analysis with global criteria, formulated through record minima of the marginal value on the dividend region, which identify exactly which candidates solve the global HJB equation and are optimal. We also exhibit parameter configurations for which a smooth-pasting root is non-optimal, and configurations for which no single-threshold strategy is optimal at all. Moreover, we prove that whenever a single-threshold strategy is optimal, it is the unique optimal strategy in the almost-everywhere sense of the dividend rate. We present a complete analysis of the single-threshold class and identify the precise parameter regions on which the strategy class must be enlarged beyond single thresholds. Numerical experiments complement the analysis by illustrating the sensitivity of the candidate and optimal thresholds to the maximal dividend rate $K$ and the operating threshold $a$.
	\medskip
	

	\medskip
	

	\section{Introduction}

	\quad 
	The optimal dividend problem dates back to de Finetti \cite{deFinetti1957}, who proposed measuring the performance of an insurance portfolio by the expected discounted dividends it can distribute before ruin, rather than by its ruin probability alone.
	The resulting optimization problem pits two opposing effects against each
	other: discounting rewards early distribution, whereas capital retained in
	the company buffers the surplus against ruin and finances future payments.
	This trade-off has generated an extensive literature at the interface of
	actuarial mathematics and stochastic control, surveyed by Albrecher and
	Thonhauser \cite{Albrecher2009}.

Within the classical diffusion approximation, the
	uncontrolled surplus evolves as
	\(X_t=x+\mu t+\sigma B_t\) with constant drift and volatility. 
	When dividends are paid at an absolutely continuous rate bounded by a
	constant, the Brownian analyses of Jeanblanc-Picqu\'e and Shiryaev
	\cite{Jeanblanc1995} and Asmussen and Taksar \cite{Asmussen1997}
	identify an optimal bang--bang feedback strategy under which no
	dividends are paid below a critical level and the maximal rate is paid
	above it. Such policies are commonly called threshold or refraction strategies
	\cite{GerberShiu2006}, and the theory has been developed further for
	spectrally negative L\'evy surplus processes in \cite{Kyprianou2012}.
	Constant rate bounds reflect liquidity, solvency, and business
	constraints \cite{Choulli2004,Paulsen2003}; linear and concave
	generalizations of the rate constraint are investigated in
	\cite{Renaud2021,Locas2024}.

A model with constant coefficients, however, cannot
	capture the fact that an insurer's profitability and risk exposure may
	themselves depend on the current financial position.  One response is to
	let an exogenous finite-state Markov chain modulate the model
	parameters, as in \cite{Jiang2012,Wei2012,Azcue2015}.  
	The present paper adopts the alternative view that the regime is
	endogenous, with the drift and volatility switching when the surplus
	crosses a prescribed level \(a\), for instance because management
	adjusts its policy once a capital target is attained.
	The uncontrolled surplus is then a threshold
	diffusion, a class intimately related to oscillating and skew Brownian
	motions, whose transition, occupation-time, and density properties have
	been studied in
	\cite{Chen2024,KeilsonWellner1978,Karatzas1984,Lejay2006,Gairat2017}; a state
	equation for control problems with two drift--diffusion pairs is
	analysed in \cite{Chen2024}.  Endogenous regime changes of a similar
	flavour appear in dividend models with bankruptcy reorganization or
	fixed transaction costs \cite{WangEndo2024,Wang2025}, and the same
	dynamics can describe withdrawals from a population or natural resource
	whose growth and volatility change at a critical stock level
	\cite{AlvarezShepp1998,Ekstrom2023}.

We now formulate the model.  Let
	\((\Omega,\mathcal F,(\mathcal F_t)_{t\geq0},\mathbb P)\) be a complete
	filtered probability space satisfying the usual conditions, and let
	\(B=\{B_t:t\geq0\}\) be an \((\mathcal F_t)\)-Brownian motion.  Fix
\(\mu_1,\mu_2\in\mathbb{R}\), \(\sigma_1,\sigma_2>0\), and an operating threshold \(a>0\). 
	Before dividends are paid, the surplus process
	\(X=\{X_t:t\geq0\}\) satisfies
	\begin{equation}\label{surplus}
		\mathrm{d}X_t
		=\bigl(\mu_1\mathbf{1}_{\{X_t\leq a\}}
		+\mu_2\mathbf{1}_{\{X_t>a\}}\bigr)\,\mathrm{d}t
		+\bigl(\sigma_1\mathbf{1}_{\{X_t\leq a\}}
		+\sigma_2\mathbf{1}_{\{X_t>a\}}\bigr)\,\mathrm{d}B_t.
	\end{equation}
Since the coefficients in \eqref{surplus} are piecewise constant and the diffusion coefficient is bounded away from zero, standard existence and uniqueness results for one-dimensional SDEs with discontinuous coefficients (cf. \cite{LeGall,Veretennikov}) yield a unique strong solution  (see Lemma 2.1 in \cite{gaozhou} for a detailed proof).	 When
	\((\mu_1,\sigma_1)=(\mu_2,\sigma_2)\), equation \eqref{surplus} reduces
	to the classical drifted Brownian surplus process.

A dividend strategy \(\pi\) is described by a
	nonnegative progressively measurable rate process
	\(l^\pi=\{l_t^\pi:t\geq0\}\), and its cumulative dividend process is
	\[
		L_t^\pi=\int_0^t l_s^\pi\,\mathrm{d}s,
		\quad t\geq0.
	\]
The controlled surplus \(U^\pi\) is then governed by
	\begin{equation}\label{suplus2}
		\begin{aligned}
			\mathrm{d}U_t^\pi
			=\bigl(\mu_1\mathbf{1}_{\{U_t^\pi\leq a\}}
			+\mu_2\mathbf{1}_{\{U_t^\pi>a\}}-l_t^\pi\bigr)\,\mathrm{d}t
			+\bigl(\sigma_1\mathbf{1}_{\{U_t^\pi\leq a\}}
			+\sigma_2\mathbf{1}_{\{U_t^\pi>a\}}\bigr)\,\mathrm{d}B_t,
			\quad U_0^\pi=x.
		\end{aligned}
	\end{equation}
Throughout, dividends are paid at an absolutely continuous rate subject
to the fixed upper bound \(K>0\).  A strategy \(\pi\) is admissible if
\begin{equation*}
	0\leq l_t^\pi\leq K,\quad t\geq0,
\end{equation*}
and if \eqref{suplus2} admits a unique strong solution.	
 We denote the class of admissible strategies by
\(\Pi^K\). Ruin occurs at
	\[
		\tau_0^\pi:=\inf\{t>0:U_t^\pi<0\}.
	\]
We write \(\mathbb{P}_x\) and \(\mathbb{E}_x\) for the probability
measure and expectation corresponding to an initial surplus \(x\ge0\).
When \(x=0\), we abbreviate them as \(\mathbb{P}\) and \(\mathbb{E}\).
	Given a discount rate \(q>0\), the value function (expected total discounted dividends until ruin) of an admissible strategy $\pi \in \Pi^K$ is defined by 
	\begin{equation*}
		V_\pi(x)
		:=\mathbb E_x\!\left[\int_0^{\tau_0^\pi}
		\mathrm e^{-qt}l_t^\pi\,\mathrm{d}t\right]
		=\mathbb E_x\!\left[\int_0^{\tau_0^\pi}
		\mathrm e^{-qt}\,\mathrm{d}L_t^\pi\right].
	\end{equation*}
The optimal value function of the control problem is
	\begin{equation}\label{value fun}
		V(x):=\sup_{\pi\in\Pi^K}V_\pi(x),\quad x\geq0.
	\end{equation}
A strategy \(\pi^*\) is called optimal if
	\(V_{\pi^*}(x)=V(x)\) for every \(x\geq0\).

For a fixed threshold \(b\), let \(V_b\) denote the
	value function generated by the corresponding single-threshold
	strategy.  Under such a strategy, dividends are paid at the maximal
	rate \(K\) whenever the surplus is above \(b\), and no dividends are
	paid otherwise.  The dynamic programming principle associates the
	control problem with a Hamilton--Jacobi--Bellman (HJB) equation \eqref{hjb} for
	the optimal value function.  Because the dividend rate enters this
	equation linearly, maximizing the Hamiltonian amounts to comparing
	the marginal value with one.  The optimal rate is zero when the
	marginal value exceeds one and is \(K\) when it is below one.  Thus,
	if a single-threshold strategy is to satisfy this feedback rule, its
	continuation and dividend regions must meet at a point where the
	marginal value equals one, leading to the smooth-pasting condition
	\(V_b'(b)=1\).  In the homogeneous model, concavity of the value
	function implies that this condition has a unique solution and
	identifies the optimal threshold
	\cite{Jeanblanc1995,Asmussen1997}.  The situation is more delicate in
	the present model because the curvature of \(V_b\) may change sign
	across the endogenous interface \(a\).  The equation \(V_b'(b)=1\)
	can therefore have several positive solutions, and such a solution
	need not satisfy the global HJB inequalities \(V_b'\geq1\) below
	\(b\) and \(V_b'\leq1\) above \(b\).  Consequently, deciding whether
	a single-threshold strategy is optimal requires a global analysis of
	all smooth-pasting candidates rather than the choice of a single
	local root.

The present paper carries out this analysis.  We first
	derive the value function of every single-threshold strategy in closed
	form, treating the cases \(b\leq a\) and \(b>a\) separately and
	including the boundary cases \(b=0\) and \(b=a\).  We then establish
	explicit existence, non-existence, uniqueness, and multiplicity
	criteria for the solutions of \(V_b'(b)=1\).  Next,
	criteria based
	on the record minima of the marginal value on the dividend region
	determine which candidate roots satisfy the global HJB equation and are
	therefore optimal.  
Three conclusions stand out.  A smooth-pasting root may fail to be
	optimal, and there are parameter configurations for which no
	single-threshold strategy is optimal, and an optimal
	single-threshold strategy, whenever it exists, is not merely the best
	member of its class but the unique optimal strategy among all
	admissible strategies (in the almost-everywhere sense of the dividend rate: every optimal strategy pays dividends at the same rate for almost every \((t,\omega)\) before ruin, and the stopped surplus and stopped cumulative dividend processes are indistinguishable).  Numerical experiments complement
	the analysis by illustrating the sensitivity of the candidate and
	optimal thresholds to the maximal dividend rate \(K\) and the operating
	threshold \(a\).

Two comments delimit the scope of these results.  First, we do not
	claim to solve the bounded-rate problem for the threshold diffusion in
	full generality.  On parameter regions where no single threshold is
	optimal, the optimal dividend region exhibits a multi-band structure: the companion paper \cite{gaozhou} solves the general problem, proving that the optimal strategy is always of zero-threshold, single-threshold, two-boundary, or three-boundary type.  Second, our non-existence results show that the
	single-threshold paradigm inherited from the homogeneous model
	genuinely fails in the presence of an endogenous interface, so that
	such a multi-band analysis is necessary rather than merely convenient.

The present paper is the second of two companion studies and complements \cite{gaozhou} in three ways. First, it supplies the single-threshold value functions in the explicit closed form (Proposition \ref{pro3.1}) on which the single-threshold cases of the classification in \cite{gaozhou} rest, and it characterizes the candidate thresholds as the roots of the scalar equations $H(b)=K/q$ and $G(b)=K/q$, whose shape is analyzed through the curvature of the fundamental solutions. Second, the record-minimum criteria, formulated through the sets $\mathcal R_g$ and $\mathcal R_K$, identify exactly which smooth-pasting candidates satisfy the global HJB equation, refining the global contact inequalities of \cite{gaozhou} into verifiable tests; the same analysis exhibits two phenomena: smooth-pasting roots that fail to be optimal and parameter regions in which no optimal single threshold exists at all, which delimit precisely where the strategy class must be enlarged, thereby motivating and localizing the multi-band constructions of \cite{gaozhou}. Third, the uniqueness result of Proposition \ref{pro:unique} strengthens the verification theorem of \cite{gaozhou} at the level of strategies: while the latter identifies an optimal feedback law but leaves the dividend rate undetermined on the indifference set of the HJB equation, we show that all optimal strategies in fact coincide almost everywhere before ruin, so that an optimal single-threshold strategy is the unique optimal strategy in the almost-everywhere sense of the dividend rate.

The remainder of the paper is organized as follows.
	Section~2 collects the fundamental solutions of the underlying ordinary
	differential equation and their analytical properties, together with
	first-passage identities and a verification lemma.  Section~3 computes
	the value functions of single-threshold strategies, their marginal values, and the smooth-pasting equations.  Section~4
	characterizes the candidate roots of the smooth-pasting equation,
	establishes the global optimality criteria, and proves that an optimal single-threshold strategy is
	the unique optimal strategy in the almost-everywhere sense of the dividend rate. Section~5 reports the
	numerical sensitivity analysis. Section~6 summarizes the
	main findings and discusses directions for future research. Auxiliary proofs are collected in the appendix.

	\section{Preliminary results}
	
	\quad This section assembles the analytical ingredients used throughout the paper: the fundamental solutions of the differential equation associated with the threshold diffusion, their monotonicity and convexity properties, first-passage identities, and a verification lemma for the control problem.
	
Let $U=\{U_t, t\ge 0\}$ denote the diffusion process defined by
	\begin{equation}\label{b0}
		d U_t=(\mu_1 \mathbf{1}_{\{U_t \le a\}} + \mu_2 \mathbf{1}_{\{U_t > a\}}-K)\, dt   + (\sigma_1 \mathbf{1}_{\{U_t \le a\}} + \sigma_2 \mathbf{1}_{\{U_t > a\}})\, dB_t, \quad U_0=x,
	\end{equation}
where $K\ge0$; this is the controlled dynamics \eqref{suplus2} under the constant maximal rate $K$, and for $K=0$ it coincides with the uncontrolled surplus \eqref{surplus}.  Let $\mathcal{A}_K$ be the infinitesimal generator of the process $U$ in \eqref{b0}, given by
	\[\mathcal{A}_K(f)  := \frac{1}{2} \left(\sigma_2^2 \mathbf{1}_{\{x>a\}} + \sigma_1^2 \mathbf{1}_{\{x \leq a\}}\right) f''(x) + (\mu_2 \mathbf{1}_{\{x>a\}} + \mu_1 \mathbf{1}_{\{x \leq a\}}-K) f'(x).\]
Writing \(\mathcal A:=\mathcal A_0\) for the generator of the
uncontrolled surplus process \eqref{surplus}, we have
\(\mathcal A_K=\mathcal A-K\frac{d}{dx}\).

We consider the homogeneous ordinary differential equation (ODE)
	\begin{equation}\label{ode1}
		(\mathcal{A}_K-q)f(x)=\frac{1}{2}\left(\sigma_1^2 \mathbf{1}_{\{x \leq a\}} + \sigma_2^2 \mathbf{1}_{\{x>a\}}\right) f''(x)+(\mu_1 \mathbf{1}_{\{x \leq a\}} + \mu_2 \mathbf{1}_{\{x>a\}}-K) f'(x)  -q f(x)=0,
	\end{equation}
for $x\in\mathbb{R}\setminus\{a\}$. The two functions $g_{K}^{\pm} \in \mathcal{C}^{1}(\mathbb{R}) \cap \mathcal{C}^{2}(\mathbb{R} \setminus \{a\})$ satisfy the ODE \eqref{ode1} with $g_K^+(-\infty)=g_K^-(+\infty)=0$ and $g_{K}^{\pm}(a)=1 $:
	\begin{equation}\label{ds}
		\begin{cases}
			g_K^-(x) = \mathrm{e}^{-\delta_2^{K+} (x-a)} \mathbf{1}_{\{x>a\}} + \left(c_-^K \mathrm{e}^{\delta_1^{K-} (x-a)} + (1-c_-^K) \mathrm{e}^{-\delta_1^{K+} (x-a)}\right) \mathbf{1}_{\{x \leq a\}}, \\[1em]
			g_K^+(x) = \mathrm{e}^{\delta_1^{K-} (x-a)} \mathbf{1}_{\{x \leq a\}} + \left((1-c_+^K) \mathrm{e}^{\delta_2^{K-} (x-a)} + c_+^K \mathrm{e}^{-\delta_2^{K+} (x-a)}\right) \mathbf{1}_{\{x>a\}},
		\end{cases}
	\end{equation}
	where the two constants $c_{\pm}^K$ are uniquely determined by the smooth pasting conditions $g_{K}^{\pm'}(a-) = g_{K}^{\pm'}(a+)$ and 
	\[\delta_1^{K-} := \frac{\sqrt{2q\sigma_1^2 + (\mu_1-K)^2} - (\mu_1-K)}{\sigma_1^2}>0, \quad \delta_2^{K-} := \frac{\sqrt{2q\sigma_2^2 + (\mu_2-K)^2} - (\mu_2-K)}{\sigma_2^2}>0,\]
	\[\delta_1^{K+} := \frac{\sqrt{2q\sigma_1^2 + (\mu_1-K)^2} + (\mu_1-K)}{\sigma_1^2}>0, \quad \delta_2^{K+} := \frac{\sqrt{2q\sigma_2^2 + (\mu_2-K)^2} + (\mu_2-K)}{\sigma_2^2}>0,\]
	and 
	\[c_-^K = \frac{\delta_1^{K+} - \delta_2^{K+}}{\delta_1^{K-} + \delta_1^{K+}}, \quad
	1-c_-^K=\frac{\delta_1^{K-} + \delta_2^{K+}}{\delta_1^{K-} + \delta_1^{K+}}>0\]
	\[c_+^K = \frac{\delta_2^{K-} - \delta_1^{K-}}{\delta_2^{K-} + \delta_2^{K+}}, \quad
	1-c_+^K=\frac{\delta_2^{K+} + \delta_1^{K-}}{\delta_2^{K-} + \delta_2^{K+}}>0.\]
Direct differentiation shows that $g_K^+$ (resp. $g_K^-$) is a positive increasing (resp. decreasing) function on $\mathbb{R}$. We use $g^{\pm}(x),\delta^{\pm}_i \text{ and } c_{\pm}$ to denote the corresponding functions or constants when $K=0$.\footnote{In the notation of the companion paper \cite{gaozhou}, $g_K^-$ and $g_K^+$ are the fundamental solutions $g_{1,K}$ and $g_{2,K}$ of (2.7)--(2.9) therein, with the dividend rate $v=K$; the function $g$ in \eqref{g} below corresponds to $W$ therein, and $\varphi_K^2$ in \eqref{fai2} corresponds to the decreasing fundamental solution of the upper regime with rate $K$. }

	\begin{lemma}\label{lem2.1}
For $K>0$, let \begin{equation}\label{theta}			\theta:=(g_K^-)''(a-)=\delta_1^{K-}\delta_1^{K+}+(\delta_1^{K+}-\delta_1^{K-})\delta_2^{K+}.
\end{equation}
The function $g_K^- $ defined by \eqref{ds} has the following analytical properties:
		\begin{enumerate}
			\item [\rm (i)] $g_K^-$ is strictly decreasing on $\mathbb{R}$ and strictly convex on $(a,+\infty)$.
			\item [\rm (ii)]  If $\theta \ge 0$, $g_K^- $ is strictly convex on $(-\infty,a]$.
			\item [\rm (iii)] If \(\theta<0\), \(g_K^-\) is strictly convex--concave on
			\((-\infty,a]\), with the unique inflection point
			\(\widehat{x}_0<a\), where \[\widehat{x}_0=a+\frac{2\ln\frac{\delta_1^{K+}}{\delta_1^{K-}}+\ln\frac{c_-^K-1}{c_-^K}}{\delta_1^{K-}+\delta_1^{K+}}.\]
		\end{enumerate}
	\end{lemma}
	The proof of Lemma \ref{lem2.1} is provided in Appendix \ref{apd1}.
	
	\begin{lemma}\label{lem2.2}
		Let \[ \psi_1(x) := \frac{\mathrm{e}^{\delta_1^{-} x} - \mathrm{e}^{-\delta_1^{+} x}}{\mathrm{e}^{\delta_1^{-} a} - \mathrm{e}^{-\delta_1^{+} a}}. \]
		$\psi_1$ has the following analytical properties:
		\begin{enumerate}
			\item[\rm (i)] $\psi_1$ is strictly increasing on $\mathbb{R}$ with $\psi_1(0)=0 $ and $ \psi_1(a)=1 $.
			\item[\rm (ii)] $\psi_1$  satisfies the ODE (\ref{ode1}) when $K=0 $ and $x\le a.$
			\item[\rm (iii)]  $\psi_1$ is concave-convex with the unique inflection point \(a_1=\frac{2}{\delta_1^+ +\delta_1^-}\ln\frac{\delta_1^+}{\delta_1^-}\).
			If \(a_1<a\), $\psi_1$ is concave-convex on $(-\infty,a]$. 
			If \(a_1\geq a\), $\psi_1$ is strictly concave on $(-\infty,a]$.
		\end{enumerate}
	\end{lemma}
Here \(a_1>0\) if and only if $\mu_1>0$, and the proof of Lemma \ref{lem2.2} is provided in Appendix \ref{apd2}.
	
	Define 
	\begin{equation}\label{g}
		g(x):=g^{+}(x) g^{-}(0) - g^{-}(x) g^{+}(0).
	\end{equation}
As a linear combination of $g^+$ and $g^-$, the function $g$ belongs to $\mathcal{C}^{1}(\mathbb{R}) \cap \mathcal{C}^{2}(\mathbb{R} \setminus \{a\})$ and solves the ODE \eqref{ode1} with $K=0$. 
		\begin{lemma}\label{lem2.3}(Lemma 2.2 in \cite{Wang2025})
		The function $g$ defined by \eqref{g} satisfies $g' > 0$ and $g(0) = 0$. 
	\end{lemma}

		\begin{remark}\label{rm0}
		It is important to relate the local solution $\psi_1(x)$ to the global solution $g(x)$ of the ODE \eqref{ode1} with $K=0$. For $a>0$, both functions satisfy the same linear ODE on $(-\infty,a]$ and share the Dirichlet boundary condition $\psi_1(0)=g(0)=0$ at the origin; together with the normalization $\psi_1(a)=1$, this implies that $g$ is proportional to $\psi_1$ on $(-\infty,a]$, with the proportionality constant $g(a)$, which is positive because $g'>0$ and $g(0)=0$ by Lemma \ref{lem2.3}. That is,
		\begin{equation}\label{2.7}
			g(x) = g(a)\psi_1(x), \quad \text{for all } x \le a
		\end{equation}
		and the proof of \eqref{2.7} is provided in Appendix \ref{apd3}.
		This proportionality preserves the logarithmic derivative across the regime-switching boundary, yielding the smooth pasting identity $\frac{g'(a)}{g(a)} = \psi_1'(a)$. 
		
By \(g(a)>0\) and Lemma \ref{lem2.2}, \(g\) inherits
the curvature of \(\psi_1\) on \((-\infty,a]\): \(g\) is strictly
concave on \((-\infty,a)\) if \(a\leq a_1\), and strictly concave on
\((-\infty,a_1)\) and strictly convex on \((a_1,a)\) if \(a>a_1\). 
	\end{remark}

We also need the curvature of \(g\) on \((a,+\infty)\).
The convexity and concavity properties of $g$ were first derived in \cite[Proposition 3.1]{Wang2025} under the additional assumption \(\mu_1,\mu_2>0\), where four cases were introduced and claimed to be mutually exclusive and collectively exhaustive. Two observations motivate a re-examination. First, the sign restriction \(\mu_1,\mu_2>0\) is in fact unnecessary for the curvature analysis.
Second, the four cases therein are not mutually exclusive. For instance, in the homogeneous case \((\mu_1,\sigma_1)=(\mu_2,\sigma_2)\) one has \(c_-=c_+=0\), and the constants therein satisfy \(\Theta=(\delta_1^-)^2>0\) and \(a_3=a_1\), so that at \(a=a_1=a_3\) the defining conditions of Cases (i), (ii) and (iii) therein hold simultaneously. We therefore re-derive and re-classify the convexity and concavity of \(g\); our four cases below are mutually exclusive and collectively exhaustive by construction. Moreover, the resulting classification and its proofs are simpler than that of \cite{Wang2025}.

For \(h>0\), it follows from \eqref{g} and \eqref{ds} with \(K=0\) that \(g(a+h)=A e^{\delta_2^- h}+B e^{-\delta_2^+ h},\) with
\begin{equation*}
	A=(1-c_+)g^-(0)>0,\qquad
	B=c_+g^-(0)-g^+(0),
\end{equation*}
so that
\begin{equation}\label{gpph}
	e^{\delta_2^+h}g''(a+h)=A(\delta_2^-)^{2}e^{(\delta_2^-+\delta_2^+)h}+B(\delta_2^+)^{2}.
\end{equation}
Denote the right-hand side of \eqref{gpph}, extended to the whole real line, by the auxiliary function
\begin{equation}\label{calE}
	\mathcal{E}(h):=A(\delta_2^-)^{2}e^{(\delta_2^-+\delta_2^+)h}+B(\delta_2^+)^{2},
	\qquad h\in\mathbb R,
\end{equation}
so that \(g''(a+h)=e^{-\delta_2^+h}\mathcal{E}(h)\) for \(h>0\). Note that \(\mathcal{E}\) is only the analytic extension of the right-hand side of \eqref{gpph}: for \(h<0\), the second derivative \(g''(a+h)\) is instead determined by the lower branch \(g(a)\psi_1(a+h)\) (Remark \ref{rm0}). The function \(\mathcal{E}\) is strictly increasing on \(\mathbb R\), with \(\mathcal{E}(h)\to B(\delta_2^+)^2\) as \(h\to-\infty\) and \(\mathcal{E}(h)\to+\infty\) as \(h\to+\infty\). Hence, if \(B\geq0\) then \(\mathcal{E}>0\) everywhere; if \(B<0\) then \(\mathcal{E}\) has a unique zero \(h_0\in\mathbb R\). Since \(g''(a+)=\mathcal{E}(0)\) by \eqref{gpph} and \(\mathcal{E}\) is strictly increasing, \(g''\) has a zero on \((a,+\infty)\) if and only if \(B<0\) and \(h_0>0\), that is, if and only if \(g''(a+)<0\). Whenever \(B<0\), define
\begin{equation}\label{x0const}
	x_0:=a+h_0=a+\frac{1}{\delta_2^-+\delta_2^+}
	\ln\frac{-B(\delta_2^+)^2}{A(\delta_2^-)^2},
\end{equation}
and \(x_0>a\) (resp.\ \(=a\), \(<a\)) if and only if \(g''(a+)<0\)
(resp.\ \(=0\), \(>0\)). In particular, if \(g''(a+)\geq0\) then \(g\)
is strictly convex on \((a,+\infty)\). 

On the other hand,
using the ODE \eqref{ode1} at \(a+\) and the smooth-pasting identity
\(g'(a)=g(a)\psi_1'(a)\) from Remark \ref{rm0},
\begin{equation*}
	\frac{\sigma_2^2}{2}\,g''(a+)=g(a)\bigl[q-\mu_2\psi_1'(a)\bigr].
\end{equation*}
Since \(g(a)>0\) and
\(\psi_1'(a)=\frac{\delta_1^-e^{\delta_1^-a}+\delta_1^+e^{-\delta_1^+a}}
{e^{\delta_1^-a}-e^{-\delta_1^+a}}\), the sign of \(g''(a+)\) is the
sign of \(	\Phi(a)\), where
\begin{equation*}
	\Phi(a):=(q-\mu_2\delta_1^-)\,e^{(\delta_1^-+\delta_1^+)a}-(q+\mu_2\delta_1^+),
	\qquad
	\Phi'(a)=(q-\mu_2\delta_1^-)\,(\delta_1^-+\delta_1^+)\,e^{(\delta_1^-+\delta_1^+)a}.
\end{equation*}
Note that \(\Phi(0)=-\mu_2(\delta_1^-+\delta_1^+)\), and that
\(q-\mu_2\delta_1^-\leq0\) forces \(\mu_2>0\). Three situations can occur:
	\begin{enumerate}
	\item[\rm (i)]
if \(q-\mu_2\delta_1^-\leq0\), then \(\Phi\) is nonincreasing with
\(\Phi(0)<0\), so \(g''(a+)<0\) for every \(a>0\);
	\item[\rm (ii)] if \(q-\mu_2\delta_1^->0\) and \(q+\mu_2\delta_1^+\leq0\) (which forces
\(\mu_2<0\)), then \(\Phi\) is strictly increasing with \(\Phi(0)>0\),
so \(g''(a+)>0\) for every \(a>0\);
	\item[\rm (iii)] if \(q-\mu_2\delta_1^->0\) and \(q+\mu_2\delta_1^+>0\), 
then \(\Phi\) is
strictly increasing to \(+\infty\) and admits a unique zero on
\(\mathbb R\), given by
\begin{equation*}
	a_3:=\frac{1}{\delta_1^-+\delta_1^+}\,
	\ln\frac{q+\mu_2\delta_1^+}{q-\mu_2\delta_1^-},\footnote{The constants \(x_0\), \(a_1\) and \(a_3\) coincide with those of \cite{Wang2025}, while \(\Theta\) therein equals \(\frac{2}{\sigma_2^2}(q-\mu_2\delta_1^-)\); moreover, our classification does not involve the constant \(a_2\) used therein.}
\end{equation*}
so that \(\Phi(a)\geq0\) if and only if \(a\geq a_3\); here \(a_3>0\)
if and only if \(\mu_2>0\). 
	\end{enumerate}
	Summarizing,
\begin{equation}\label{crit2}
	g''(a+)\geq0 \quad\Longleftrightarrow\quad q-\mu_2\delta_1^->0\ \text{and}\ a\geq a_3,
\end{equation}
where the definition of \(a_3\) is extended by
\[ a_3:=
\begin{cases}
	\frac{1}{\delta_1^-+\delta_1^+}\,
	\ln\frac{q+\mu_2\delta_1^+}{q-\mu_2\delta_1^-}, & \text{if } q-\mu_2\delta_1^->0\ \text{and}\ q+\mu_2\delta_1^+>0,\\
	-\infty, & \text{otherwise}.
\end{cases}
\]
With this convention, \eqref{crit2} holds in every situation.
	
\smallskip\noindent\textbf{Classification.}
By \eqref{crit2} and the alternatives \(a\leq a_1\) versus \(a>a_1\),
exactly one of the following four mutually exclusive and collectively
exhaustive cases occurs:
\begin{equation*}
	\begin{aligned}
		&\textbf{Case (1).}\ q-\mu_2\delta_1^->0\ \text{and}\ a_3\leq a\leq a_1.
		&&\textbf{Case (2).}\ a\leq a_1,\ \text{and}\ \left( q-\mu_2\delta_1^-\leq0\ \text{or}\ a<a_3\right).\\[2pt]
		&\textbf{Case (3).}\ q-\mu_2\delta_1^->0,\ a_1<a\ \text{and}\ a_3\leq a.
		&&\textbf{Case (4).}\ a_1<a,\ \text{and}\ \left(q-\mu_2\delta_1^-\leq0\ \text{or}\ a<a_3\right).
	\end{aligned}
\end{equation*}

\begin{lemma}\label{lem2.4}
The function $g$ has the
	following convexity and concavity properties:
	\begin{enumerate}
		\item[\rm (i)] Under Case~{\rm (1)}, \(g\) is strictly concave on
		\((-\infty,a)\) and strictly convex on \((a,+\infty)\), where \(x_0\leq a\)
		whenever \(x_0\) is well-defined.
		\item[\rm (ii)] Under Case~{\rm (2)}, \(g\) is strictly concave on
		\((-\infty,x_0)\) and strictly convex on \((x_0,+\infty)\), with \(a<x_0\).
		\item[\rm (iii)] Under Case~{\rm (3)}, \(g\) is strictly concave on
		\((-\infty,a_1)\) and strictly convex on \((a_1,+\infty)\), with \(a_1<a\).
		\item[\rm (iv)] Under Case~{\rm (4)}, \(g\) is strictly concave on
		\((-\infty,a_1)\), strictly convex on \((a_1,a)\), strictly concave on
		\((a,x_0)\), and strictly convex on \((x_0,+\infty)\), with
		\(a_1<a<x_0\).
	\end{enumerate}
\end{lemma}
\begin{proof}
	Recall from Remark \ref{rm0}: the curvature of \(g\)
	below \(a\) is that of \(\psi_1\); and \(\mathcal{E}\) defined in \eqref{calE} is strictly
	increasing in \(h\) and tends to \(+\infty\), so that above \(a\) one
	of two alternatives occurs: if \(g''(a+)\geq0\), then
	\(g''(a+h)>0\) for every \(h>0\), i.e., \(g\) is strictly convex on
	\((a,+\infty)\), and \(x_0\leq a\) whenever \(x_0\) in \eqref{x0const}
	is well-defined; if \(g''(a+)<0\), then
	\(B(\delta_2^+)^2<-A(\delta_2^-)^2<0\), so the
	point \(x_0\) is well-defined with \(x_0>a\), and \(g\) is strictly
	concave on \((a,x_0)\) and strictly convex on \((x_0,+\infty)\). The
	sign of \(g''(a+)\) is given by \eqref{crit2}.
	
Case (1). \(q-\mu_2\delta_1^->0\) and \(a_3\leq a\leq a_1\). By
	\eqref{crit2}, \(g''(a+)\geq0\); hence \(g\) is strictly convex on
	\((a,+\infty)\), and \(x_0\leq a\) whenever \(x_0\) is well-defined.
	Since \(a\leq a_1\), \(g\) is strictly concave on \((-\infty,a)\). 
	This	proves {\rm(i)}.
	
Case (2). \(a\leq a_1\), and \(q-\mu_2\delta_1^-\leq0\) or \(a<a_3\).
	The last condition is the negation of \eqref{crit2}, so
	\(g''(a+)<0\); hence \(x_0\) is well-defined with \(x_0>a\), and
	\(g\) is strictly concave on \((a,x_0)\) and strictly convex on
	\((x_0,+\infty)\). Since \(a\leq a_1\), \(g\) is also strictly
	concave on \((-\infty,a)\); as \(g\in C^1\), the strict concavity glues
	across \(a\), so \(g\) is strictly concave on \((-\infty,x_0)\). 
	This proves {\rm(ii)}.
	
Case (3). \(q-\mu_2\delta_1^->0\), \(a_1<a\) and \(a_3\leq a\). By
	\eqref{crit2}, \(g''(a+)\geq0\), so \(g\) is strictly convex on
	\((a,+\infty)\). Since \(a>a_1\), \(g\) is strictly concave on
	\((-\infty,a_1)\) and strictly convex on \((a_1,a)\); as \(g\in C^1\), the
	strict convexity glues across \(a\), so \(g\) is strictly convex on
	\((a_1,+\infty)\). 
	This proves {\rm(iii)}.
	
Case (4). \(a_1<a\), and \(q-\mu_2\delta_1^-\leq0\) or \(a<a_3\). As
	in Case (2), \(g''(a+)<0\), so \(x_0\) is well-defined with
	\(x_0>a\), and \(g\) is strictly concave on \((a,x_0)\) and strictly
	convex on \((x_0,+\infty)\); since \(a>a_1\), \(g\) is strictly
	concave on \((-\infty,a_1)\) and strictly convex on \((a_1,a)\).
	 This	proves {\rm(iv)}.
\end{proof}

\smallskip	
Let \(X\) denote the diffusion obtained from \eqref{surplus} (also \eqref{b0} by setting
	\(K=0\)), and let \(U\) be the diffusion in \eqref{b0}.  For \(d\geq0\),
	define the first-passage times
	\begin{equation*}
		\tau_d = \inf\{t > 0: X_t = d\}, \quad \tau_d^K = \inf\{t > 0: U_t = d\}
	\end{equation*}
	with the convention $\inf \emptyset=+\infty.$
The Laplace transforms of these first-passage times can be easily obtained from Lemma 2.4 in \cite{Wang2025} or Lemma 1 in \cite{Chen2024}:
	\begin{equation}\label{expect1}
		\mathbb{E}_x \left[ \mathrm{e}^{-q \tau_b} \mathbf{1}_{\{\tau_b < \tau_0\}} \right] = \frac{g^{+}(0)g^{-}(x)-g^{-}(0)g^{+}(x)}{g^{+}(0)g^{-}(b)-g^{-}(0)g^{+}(b)}=\frac{g(x)}{g(b)}, \quad \text{for }   0\le x\le b\ \text{with \(b>0\)},
	\end{equation}
	and 
	\begin{equation}\label{expect2}
		\mathbb{E}_x \left[ \mathrm{e}^{-q \tau_b^K} \mathbf{1}_{\{\tau_b^K < +\infty\}} \right] = \frac{g^-_K(x)}{g^-_K(b)},\quad \text{for } x\geq b.
	\end{equation}
In particular, if $b>a$, then the identity \eqref{expect2} reduces to
	\begin{equation*}
		\mathbb{E}_x \left[ \mathrm{e}^{-q \tau_b^K} \mathbf{1}_{\{\tau_b^K < +\infty\}} \right] =\frac{\mathrm{e}^{-\delta_2^{K+} (x-a)}}{\mathrm{e}^{-\delta_2^{K+} (b-a)}}:= \frac{\varphi^2_K(x)}{\varphi^2_K(b)}, \quad \text{for } x\geq b>a,
	\end{equation*}
	where 
	\begin{equation}\label{fai2}
		\varphi^2_K(x):=\mathrm{e}^{-\delta_2^{K+} (x-a)}.
	\end{equation}
Direct substitution shows that $\varphi^2_K(x) $ satisfies the ODE \eqref{ode1} on $(a,+\infty)$.

Similarly, if $0<b<a$, the drift and diffusion coefficients remain constant as long as $X_t < b$, and the classical formulas for functionals of Brownian motion with drift (see \cite[Section~2.2.4, p.~250]{handbook}) give,
	\begin{equation*}
		\mathbb{E}_x \left[ \mathrm{e}^{-q \tau_b} \mathbf{1}_{\{\tau_b < \tau_0\}} \right] = \frac{\psi_1(x)}{\psi_1(b)}, \quad \text{for }0\le x\le b<a\ \text{with }b>0.
	\end{equation*} 
	
We close this section with the verification lemma for the control problem \eqref{value fun}. 
It coincides with Lemma 2.2 of the companion paper \cite{gaozhou} (with the maximal rate $K$ in place of $M$), where it is proved by localization and the Meyer--It\^o formula; the proof is therefore omitted here.
	
	\begin{lemma}[Verification Lemma]\label{vl}
		Suppose that $\pi^* \in \Pi^K$ is such that $V_{\pi^*}\in\mathcal C^{1}([0,+\infty))$, and that there exists a finite set $\mathcal S\subset(0,+\infty)$ containing $a$ for which $V_{\pi^*}$ is $\mathcal C^2$ on $(0,+\infty)\setminus\mathcal S$ with bounded one-sided second derivatives at every point of $\mathcal S$. Suppose also that $V_{\pi^*}$ satisfies the HJB equation
		\begin{equation}\label{hjb}
			(\mathcal{A}-q)V_{\pi^*}(x)+\sup_{u\in[0,K]} u\,(1 - V_{\pi^*}'(x))
			= 0
		\end{equation}
for all $x\in(0,+\infty)\setminus\mathcal S$, with $V_{\pi^*}(0)=0$ and $V_{\pi^*}\geq0$. Then $\pi^*$ is an optimal strategy for the control problem.
	\end{lemma}

\section{Value functions of single-threshold strategies}

The control-dependent part of the Hamiltonian is
		affine in the dividend rate, so its pointwise maximizer over
		\([0,K]\) can be chosen to be of bang--bang type, that is, dividends are paid either at
		rate \(K\) or at rate \(0\).  The simplest
		state-dependent bang--bang feedback strategy is a single-threshold
		strategy.  Under such a strategy, dividends are paid at the maximal
		rate \(K\) when the surplus exceeds a threshold \(b\), and no
		dividends are paid below it.  Because this rule is simple to describe
		and implement, it is a natural dividend policy for a company to
		adopt. We therefore investigate when a single-threshold strategy satisfies
	the verification conditions of Lemma \ref{vl}, where $\mathcal S$ may be taken to be $\{a,b\}$, and how the optimal
threshold can be determined.

For each $b\ge0$, the single-threshold strategy $\pi_b\in\Pi^K$ pays dividends at the maximal rate $K$ whenever the controlled surplus lies strictly above the level $b$, and pays nothing otherwise:
\[ l_t^{\pi_b}=K\mathbf{1}_{\{U_t^b > b\}}=
\begin{cases}
	K, & \text{if } U_t^{b}>b,\\
	0, & \text{if } U_t^{b}\le b.
\end{cases}
\]
Here and throughout we write $U^b:=U^{\pi_b}$ for the surplus controlled by $\pi_b$; by \eqref{suplus2} it satisfies
\begin{equation*}
	dU_t^b=(\mu_1 \mathbf{1}_{\{U_t^b \le a\}} + \mu_2 \mathbf{1}_{\{U_t^b > a\}}-K\mathbf{1}_{\{U_t^b > b\}})\, dt   + (\sigma_1 \mathbf{1}_{\{U_t^b \le a\}} + \sigma_2 \mathbf{1}_{\{U_t^b > a\}})\, dB_t.
\end{equation*}  
For $b=0$ this is exactly the process $U$ defined in \eqref{b0}, so that $U^0=U$ up to the ruin time. 
The value function associated with $\pi_b$ is denoted by $V_b(x):=V_{\pi_b}(x)$.
A unified closed form of $V_b$, valid for all $b\ge0$ without distinguishing $b\le a$ from $b>a$, is given in \cite[Proposition 2.7]{gaozhou}. The following proposition refines it into regime-adapted explicit formulas, which are consistent with the unified form by the proportionality $g(x)=g(a)\psi_1(x)$ for $x\le a$ (Remark \ref{rm0}), and on which the candidate-root analysis of Section 4 is built.

\begin{proposition}\label{pro3.1}
	The value function $V_0$ of the threshold strategy $\pi_0$ is given by 
	\begin{equation*}
		V_0(x)=\frac{K}{q}-\frac{K}{q}\frac{g_K^-(x)}{g_K^-(0)},\quad x \ge 0.
	\end{equation*}
	If $0<b\le a$, then the value function $V_b$ of the threshold strategy $\pi_b$ is given by 
	\begin{equation}\label{3.3}
		V_b(x)=
		\begin{cases}
			C_1(b)\,\psi_1(x), & 0\le x\le b,\\
			\dfrac{K}{q}+C_2(b)\,g_K^{-}(x), & x>b.
		\end{cases}
	\end{equation}
	where 
	\begin{equation}\label{3.4}
		C_1(b)=\frac{K}{q}\frac{ g_{K}^{-}{}'(b)}
		{\psi_1(b)\, g_{K}^{-}{}'(b)-\psi_1'(b)\, g_{K}^{-}(b)},
		\quad
		C_2(b)=\frac{K}{q}\frac{ \psi_1'(b)}
		{\psi_1(b)\, g_{K}^{-}{}'(b)-\psi_1'(b)\, g_{K}^{-}(b)}.
	\end{equation}
	If $b>a$, then the value function $V_b$ of the threshold strategy $\pi_b$ is given by 
	\begin{equation}\label{value2}
		V_b(x)=
		\begin{cases}
			D_1(b)\,g(x), & 0\le x\le b,\\
			\dfrac{K}{q}+D_2(b)\,\varphi_K^{2}(x), & x>b.
		\end{cases}
	\end{equation}
	where
	\begin{equation}\label{eq3.6}
		D_1(b)=\frac{K}{q}\frac{\varphi_K^{2\,\prime}(b)}
		{g(b)\varphi_K^{2\,\prime}(b)-g'(b)\varphi_K^{2}(b)},
		\quad
		D_2(b)=\frac{K}{q}\frac{g'(b)}
		{g(b)\varphi_K^{2\,\prime}(b)-g'(b)\varphi_K^{2}(b)}.
	\end{equation}	
\end{proposition}
\begin{proof}
	The proof proceeds in three steps.  Step 1 treats the
	degenerate case $b=0$ directly.  For $b>0$, Step 2 constructs an
	explicit $C^1$-pasted candidate from the ODEs associated with the two
	dividend regions.  Step 3 identifies this candidate with $V_b$ by
	means of the Meyer--It\^o formula.

	{\bf Step 1: Value function in the case of $\bf b=0$.} Under $\pi_0$, dividends are paid at rate $K$ whenever
	the surplus is positive.  Thus $U^0=U$, and \eqref{expect2} gives
	\begin{align*}
		V_0(x)
		=\mathbb E_x\!\left[
		\int_{0}^{\tau_0^{K}}e^{-qt}K\,dt
		\right]
		=\frac{K}{q}
		\left(
		1-\mathbb E_x\!\left[
		e^{-q\tau_0^{K}}\mathbf 1_{\{\tau_0^{K}<+\infty\}}
		\right]
		\right)
		=\frac{K}{q}-\frac{K}{q}\frac{g_K^-(x)}{g_K^-(0)},
		\qquad x\ge0.
	\end{align*}

	{\bf Step 2: A $C^1$ candidate obtained from the ODEs for $b>0$.}
	Fix $b>0$.  Let $ \widehat{V}_b(x)$ be the function defined by the
	right-hand side of \eqref{3.3} when $0<b\le a$, and by the right-hand
	side of \eqref{value2} when $b>a$, with the constants given by
	\eqref{3.4} and \eqref{eq3.6}, respectively.
	The constants $C_i(b), \ D_i(b)$, $i=1,2$, are well defined.
	Indeed, for $0<b\le a$, Lemma \ref{lem2.2} gives
	$\psi_1(b)>0$ and
	$\psi_1'(b)>0$.  Moreover, Lemma \ref{lem2.1} and $g_K^-(+\infty)=0$ give $g_K^-(b)>0$ and $(g_K^-)'(b)<0$.
	Consequently,
	\[
	\psi_1(b)(g_K^-)'(b)-\psi_1'(b)g_K^-(b)<0,
	\qquad 0<b\le a.
	\]
	Similarly, for $b>a$, Lemma \ref{lem2.3} gives $g(b)>0$ and
	$g'(b)>0$, while $\varphi_K^2(b)>0$ and
	\[
	\varphi_K^{2\,\prime}(b)
	=-\delta_2^{K+}\varphi_K^2(b)<0.
	\]
	Hence
	\[
	g(b)\varphi_K^{2\,\prime}(b)
	-g'(b)\varphi_K^2(b)<0,
	\qquad b>a.
	\]
	In particular,
	\[
	C_1(b),D_1(b)>0
	\quad\text{and}\quad
	C_2(b),D_2(b)<0.
	\]
	
	A direct substitution shows that the one-sided values
	and derivatives of $ \widehat{V}_b$ coincide at $b$.  For $0<b\le a$,
	\[
	C_1(b)\psi_1(b)
	=
	\frac Kq+C_2(b)g_K^-(b),
	\qquad
	C_1(b)\psi_1'(b)
	=
	C_2(b)(g_K^-)'(b).
	\]
	Analogously, for $b>a$,
	\[
	D_1(b)g(b)
	=
	\frac Kq+D_2(b)\varphi_K^2(b),
	\qquad
	D_1(b)g'(b)
	=
	D_2(b)\varphi_K^{2\,\prime}(b).
	\]
	Since $\psi_1,\varphi_K^2\in C^2(\mathbb R)$ and
	$g,g_K^-\in C^{1}(\mathbb R)\cap C^{2}(\mathbb R\setminus\{a\})$,
	the pasting identities at $b$ imply that
	\[
	 \widehat{V}_b\in C^1(0,+\infty)
	\cap
	C^2\bigl((0,+\infty)\setminus\{a,b\}\bigr).
	\]
	
	Recall that \(\psi_1\) and $g$ solve the ODE \eqref{ode1} with $K=0$ for \(x\le a\), while
$\varphi_K^2$ solves the corresponding ODE on \((a,+\infty)\), and $g_K^-$ solves it on \(\mathbb R\setminus\{a\}\).
	By construction, $ \widehat{V}_b$ satisfies the ODE associated
	with the no-dividend region below $b$ and the ODE associated with the
	maximal-dividend region above $b$:
	\begin{equation}\label{ODEW1}
		(\mathcal A-q) \widehat{V}_b(x)=0,
		\qquad x\in(0,b)\setminus\{a\},
	\end{equation}
	and
	\begin{equation}\label{ODEW2}
		(\mathcal A_K-q) \widehat{V}_b(x)+K=0,
		\qquad x\in(b,+\infty)\setminus\{a\}.
	\end{equation}
	Moreover,
\begin{equation}\label{bound}
		 \widehat{V}_b(0)=0,
	\qquad
	0\le  \widehat{V}_b(x)\le\frac Kq,
	\qquad
	\lim_{x\to+\infty} \widehat{V}_b(x)=\frac Kq.
\end{equation}
	Indeed, the signs of the constants and the monotonicity of
	$\psi_1,g,g_K^-,\varphi_K^2$ imply that $ \widehat{V}_b$ is increasing from $0$
	to $K/q$.  The explicit formulas also show that $ \widehat{V}_b'$ is bounded.

	{\bf Step 3: Identification of the candidate with
		$V_b$.}
	Fix $b>0$ and $x\ge0$.  Since $ \widehat{V}_b$ is $C^1$ across
	$a$ and $b$ and is piecewise $C^2$ away from these points, the
	Meyer--It\^o formula (Chapter IV, Theorem 70 in \cite{Protter2004}, also called the
	It\^o--Tanaka--Meyer formula) applies to $e^{-qt} \widehat{V}_b(U_t^b)$.  
	Using the two ODEs \eqref{ODEW1} and \eqref{ODEW2} from Step 2, for every $t\ge0$ we
	obtain
	\begin{align*}
		&	e^{-q(t\wedge\tau_0^{\pi_b})}
		 \widehat{V}_b\bigl(U_{t\wedge\tau_0^{\pi_b}}^b\bigr)\\
		={}& \widehat{V}_b(x)+\int_0^{t\wedge\tau_0^{\pi_b}}e^{-qs}
		(\mathcal A-q) \widehat{V}_b(U_s^b)
		\mathbf 1_{\{U_s^b\le b\}}\,ds+\int_0^{t\wedge\tau_0^{\pi_b}}e^{-qs}
		(\mathcal A_K-q) \widehat{V}_b(U_s^b)
		\mathbf 1_{\{U_s^b>b\}}\,ds
		+M_t\\
		={}& \widehat{V}_b(x)
		-
		\int_0^{t\wedge\tau_0^{\pi_b}}
		e^{-qs}K\mathbf 1_{\{U_s^b>b\}}\,ds
		+M_t,
	\end{align*}
	where
	\[
	M_t
	=
	\int_0^{t\wedge\tau_0^{\pi_b}}
	e^{-qs}
	\left(
	\sigma_1\mathbf 1_{\{U_s^b\le a\}}
	+
	\sigma_2\mathbf 1_{\{U_s^b>a\}}
	\right)
	 \widehat{V}_b'(U_s^b)\,dB_s.
	\]
	Since $ \widehat{V}_b'$ and $\sigma$ are bounded, $M$ is a 
	martingale.  Taking expectations therefore gives
	\[
	 \widehat{V}_b(x)
	=
	\mathbb E_x\!\left[
	e^{-q(t\wedge\tau_0^{\pi_b})}
	 \widehat{V}_b\bigl(U_{t\wedge\tau_0^{\pi_b}}^b\bigr)
	\right]
	+
	\mathbb E_x\!\left[
	\int_0^{t\wedge\tau_0^{\pi_b}}
	e^{-qs}K\mathbf 1_{\{U_s^b>b\}}\,ds
	\right].
	\]
	Now let $t\to+\infty$.  Because $ \widehat{V}_b$ is bounded,
	$ \widehat{V}_b(0)=0$, and $U_{\tau_0^{\pi_b}}^b=0$ on
	$\{\tau_0^{\pi_b}<+\infty\}$, bounded convergence implies
	\[
	\lim_{t\to+\infty}
	\mathbb E_x\!\left[
	e^{-q(t\wedge\tau_0^{\pi_b})}
	 \widehat{V}_b\bigl(U_{t\wedge\tau_0^{\pi_b}}^b\bigr)
	\right]
	=0.
	\]
	The integrand in the second term is nonnegative and
	increasing in $t$, so monotone convergence gives
	\[
	 \widehat{V}_b(x)
	=
	\mathbb E_x\!\left[
	\int_0^{\tau_0^{\pi_b}}
	e^{-qs}K\mathbf 1_{\{U_s^b>b\}}\,ds
	\right]
	=
	V_b(x).
	\]
	Therefore $V_b= \widehat{V}_b$ is given by
	\eqref{3.3} when $0<b\le a$, and by \eqref{value2} when
	$b>a$.  Evaluating these formulas at $x=b$ also gives
	\begin{equation}\label{vbb}
		V_b(b)
		=
		\frac Kq\,
		\frac{\psi_1(b)(g_K^-)'(b)}
		{\psi_1(b)(g_K^-)'(b)-\psi_1'(b)g_K^-(b)},
		\qquad 0<b\le a,
	\end{equation}
	and
	\begin{equation}\label{3.18}
		V_b(b)
		=
		\frac Kq\,
		\frac{g(b)\varphi_K^{2\,\prime}(b)}
		{g(b)\varphi_K^{2\,\prime}(b)-g'(b)\varphi_K^2(b)},
		\qquad b>a.
	\end{equation}
\end{proof}

\begin{remark}\label{rm:threshold-markov}
The strong Markov property gives an alternative probabilistic
		representation of $V_b$ in terms of its value at the threshold.  For
		every $b>0$,
		\begin{equation}\label{value0}
			V_b(x)=
			\begin{cases}
				\mathbb E_x\!\left[
				e^{-q\tau_b}\mathbf 1_{\{\tau_b<\tau_0\}}
				\right]V_b(b),
				&0\le x\le b,\\[6pt]
				\dfrac Kq+
				\left(V_b(b)-\dfrac Kq\right)
				\mathbb E_x\!\left[
				e^{-q\tau_b^K}
				\mathbf 1_{\{\tau_b^K<+\infty\}}
				\right],
				&x>b,
			\end{cases}
		\end{equation}
	and its proof is given in Appendix \ref{apd5}. 
Combining the representation \eqref{value0} with the Laplace transform
identities \eqref{expect1}, \eqref{expect2} and Remark \ref{rm0}, we obtain, for \(b>0\),
\begin{equation}\label{value1}
	V_b(x)=
	\begin{cases}
		\dfrac{g(x)}{g(b)}V_b(b),
		&0\le x\le b,\\[6pt]
		\dfrac Kq+
		\left(V_b(b)-\dfrac Kq\right)
		\dfrac{g_K^-(x)}{g_K^-(b)},
		&x>b.
	\end{cases}
\end{equation}
The representation \eqref{value0} also explains the
origin of the candidate \( \widehat{V}_b\) defined in the proof of Proposition \ref{pro3.1}.  It
reduces the determination of the whole value function to the single
number \(V_b(b)\).  Motivated by Locas and Renaud \cite{Locas2024}, to guess this number, one may formally approximate
\(\pi_b\) by a hysteresis strategy \(\pi_b^n\).  Under \(\pi_b^n\),
dividends are paid at rate \(K\) after the surplus reaches \(b\) and
continue to be paid until it falls to \(b-1/n\); no dividends are then
paid until the surplus returns to \(b\).  Applying the strong Markov
property at \(b\) and \(b-1/n\) gives two linear equations for
\(V_b^n(b)\) and \(V_b^n(b-1/n)\).  Solving these equations and
letting \(n\to+\infty\), equivalently applying L'H\^opital's rule to
the resulting quotients of Laplace transforms, leads exactly to
\eqref{vbb} and \eqref{3.18}.  Substituting these limiting values
into \eqref{value1} produces the piecewise formulas \eqref{3.3} and
\eqref{value2}, together with the associated \(C^1\)-pasting constants.
This approximation is used only as motivation.  
 Instead of proving the
convergence of the hysteresis approximations, the proof above takes
the resulting formulas as the definition of  \( \widehat{V}_b\) and verifies
directly, through the Meyer--It\^o formula, that \(\widehat{V}_b=V_b\).
\end{remark}

The following corollary computes the marginal value of a single-threshold strategy explicitly and reduces the smooth-pasting condition to the scalar equations on which the candidate-root analysis of Section 4 is built. Since it follows readily from Proposition \ref{pro3.1} by differentiation and rearrangement, its proof is omitted.
\begin{corollary}\label{cor}
The marginal value of the single-threshold strategy $\pi_b$ is given by 
\[
V_b'(x)=
\begin{cases}
	-\frac{K}{q}\frac{(g_K^-)'(x)}{g_K^-(0)},&\text{if }x\geq0, b=0,\\
	C_1(b)\psi_1'(x),
	&\text{if }0\leq x\leq b,\ 0<b\leq a,\\[4pt]
	C_2(b)(g_K^-)'(x),
	&\text{if }x>b,\ 0<b\leq a,\\[7pt]
	D_1(b)g'(x),
	&\text{if }0\leq x\leq b,\ b>a,\\[4pt]
	D_2(b)\varphi_K^{2\,\prime}(x),
	&\text{if }x>b,\ b>a.
\end{cases}
\]
		Consequently, for $b>0$ the smooth-pasting condition $V_b'(b)=1$ is equivalent to
\begin{equation}\label{v'=1}
	H(b):=	\frac{\psi_1(b)}{\psi_1'(b)}
	-\frac{g_K^-(b)}{(g_K^-)'(b)}
	=\frac{K}{q},\quad \text{for }0<b\leq a,
\end{equation}
or
\begin{equation}\label{v'=1-above}
	G(b):=	\frac{g(b)}{g'(b)}
	-\frac{\varphi_K^2(b)}{(\varphi_K^2)'(b)}
	=\frac{K}{q},\quad \text{for } b>a.
\end{equation}
\end{corollary}

\section{Optimal single-threshold strategy}

This section identifies the optimal strategy within the
class of single-threshold strategies studied in Section 3.  
The next lemma establishes the HJB equation as a necessary condition
for the optimality of a single-threshold strategy. Its proof is given
in Appendix \ref{apd6}.

\begin{lemma}\label{lem:HJB-necessity}
	If \(\pi_b\) is optimal for some \(b\geq0\), then \(V_b=V\).
	Moreover, \(V_b\) satisfies the HJB equation \eqref{hjb} for every
	\(x\in(0,+\infty)\setminus\{a,b\}\), as well as the following global derivative
	conditions \eqref{hjbv}:
	\begin{equation}\label{hjbv}
		\begin{cases}
			V_b'(x)\geq1, & 0<x\leq b,\\
			V_b'(x)\leq1, & x>b.
		\end{cases}
	\end{equation}
 In particular, 
	\begin{equation} \label{v'}
V_b'(b)=1 \qquad \text{for }
b>0.
		\end{equation}
\end{lemma}

The following proposition shows that an optimal single-threshold strategy is necessarily the unique optimal strategy. Here and throughout, uniqueness of strategies is understood in the almost-everywhere sense of the dividend rate: two admissible strategies are identified when their dividend-rate processes coincide for almost every \((t,\omega)\) before ruin, that is, up to a \(dt\otimes\mathbb P_x\)-null set.
	\begin{proposition}\label{pro:unique}
		Let \(b\geq0\).  If the single-threshold strategy \(\pi_b\) is
		optimal, then it is the unique optimal strategy
		in the almost-everywhere sense of
		the dividend rate: every optimal strategy
		\(\pi=(l_t^\pi)_{t\geq0}\in\Pi^K\) satisfies
		\[
		l_t^\pi
		=
		K\mathbf 1_{\{V_b'(U_t^\pi)<1\}},
		\qquad\text{for almost every }t<\tau_0^\pi,\ 
		\mathbb P_x\text{-almost surely, for every }x>0,
		\]
		and the feedback law \(x\mapsto K\mathbf 1_{\{V_b'(x)<1\}}\)
		coincides with the rule of \(\pi_b\) outside the finite
		indifference set \(\{V_b'=1\}\).  Consequently, at most one
		single-threshold strategy can be optimal, and whenever one is
		optimal, no strategy outside the single-threshold class is
		optimal, and the stopped surplus and stopped cumulative dividend
		processes of all optimal strategies are indistinguishable.
	\end{proposition}
	
	\begin{proof}
		{\bf Step 1: The defect function.}
		Since \(\pi_b\) is optimal, Lemma \ref{lem:HJB-necessity} gives
		\(V_b=V\) and shows that \(V_b\) satisfies the HJB equation
		\eqref{hjb} on \((0,+\infty)\setminus\{a,b\}\) together with the
		global derivative conditions \eqref{hjbv}.  Moreover, \(V_b\) is
		\(\mathcal C^1\) on \([0,+\infty)\), piecewise \(\mathcal C^2\)
		with bounded one-sided second derivatives, bounded, and satisfies
		\(V_b(0)=0\). 
For \(x\in(0,+\infty)\setminus\{a,b\}\) and \(l\in[0,K]\), define the defect function
\[
D(x,l):=(\mathcal A-q)V_b(x)+l\bigl(1-V_b'(x)\bigr).
\]
By the HJB equation \eqref{hjb},
\[
D(x,l)=
\begin{cases}
	-l\,\bigl(V_b'(x)-1\bigr), & V_b'(x)>1,\\[2pt]
	(l-K)\,\bigl(1-V_b'(x)\bigr), & V_b'(x)<1,\\[2pt]
	0, & V_b'(x)=1.
\end{cases}
\]
		Then, $D(x,l)\leq 0$ for every \(l\in[0,K]\), and it
		vanishes if and only if \(l=0\) on \(\{V_b'>1\}\), \(l=K\) on
		\(\{V_b'<1\}\), with no restriction on \(\{V_b'=1\}\). 
		
		{\bf Step 2: A defect identity.}
		Fix \(x>0\) and let \(\pi=(l_t^\pi)_{t\geq0}\in\Pi^K\) be
		arbitrary, with controlled surplus \(U^\pi\) and ruin time
		\(\tau_0^\pi\).  
		The Meyer--It\^o formula (Chapter IV, Theorem 70 in
		\cite{Protter2004}) applies to \(V_b(U_t^{\pi})\)
for every \(t\geq0\),
		\begin{align}
			e^{-q(t\wedge\tau_0^{\pi})}V_b(U_{t\wedge\tau_0^{\pi}}^{\pi})
			={}&
			V_b(x)
			+
			\int_0^{t\wedge\tau_0^{\pi}}
			e^{-qs}
			\Bigl[
			(\mathcal A-q)V_b(U_s^{\pi})-l_s^\pi V_b'(U_s^{\pi})
			\Bigr]\,ds
			+M_t,\label{eq:ito-vb}
		\end{align}
		where
		\[
		M_t
		:=
		\int_0^{t\wedge\tau_0^{\pi}}
		e^{-qs}\,
		\left(
		\sigma_1\mathbf 1_{\{U_s^\pi\le a\}}
		+
		\sigma_2\mathbf 1_{\{U_s^\pi>a\}}
		\right)\,V_b'(U_s^{\pi})\,dB_s .
		\]		
		Adding the dividend integral to both sides of \eqref{eq:ito-vb}
		and using the definition of \(D\),
	\begin{align}
	e^{-q(t\wedge\tau_0^{\pi})}V_b(U_{t\wedge\tau_0^{\pi}}^{\pi})
	+
	\int_0^{t\wedge\tau_0^{\pi}}e^{-qs}l_s^\pi\,ds
	=
	V_b(x)
	+
	\int_0^{t\wedge\tau_0^{\pi}}
	e^{-qs}\,D\bigl(U_s^{\pi},l_s^\pi\bigr)\,ds
	+M_t .
	\label{eq:ito-defect}
\end{align}
Since \(V_b'\) and \(\sigma\) are bounded, the
		integrand of \(M\) is bounded, so \(M\) is a martingale with mean
		zero.  Taking expectations in \eqref{eq:ito-defect}
therefore gives
		\[
		\mathbb E_x\!\left[
		e^{-q(t\wedge\tau_0^{\pi})}V_b(U_{t\wedge\tau_0^{\pi}}^{\pi})
		\right]
		+
		\mathbb E_x\!\left[
		\int_0^{t\wedge\tau_0^{\pi}}e^{-qs}l_s^\pi\,ds
		\right]
		=
		V_b(x)
		+
		\mathbb E_x\!\left[
		\int_0^{t\wedge\tau_0^{\pi}}
		e^{-qs}\,D\bigl(U_s^{\pi},l_s^\pi\bigr)\,ds
		\right].
		\]
		Letting \(t\to+\infty\),
	 we have
		\begin{align}\label{eq:defect-identity}
			V_\pi(x)
			=	\mathbb E_x\!\left[
			\int_0^{\tau_0^{\pi}}e^{-qs}l_s^\pi\,ds
			\right]
			=
			V_b(x)
			+
			\mathbb E_x\!\left[
			\int_0^{\tau_0^{\pi}}
			e^{-qs}\,D\bigl(U_s^{\pi},l_s^\pi\bigr)\,ds
			\right].
		\end{align}
	since
		\(V_b(U_{\tau_0^{\pi}})= V_b(0)=0\).
		Therefore \(\pi\) is optimal if and only if
		\(D(U_t^\pi,l_t^\pi)=0\) for almost every \((t,\omega)\) with
		\(t<\tau_0^\pi\), that is, if and only if \(l_t^\pi=0\) on
		\(\{V_b'(U_t^\pi)>1\}\) and \(l_t^\pi=K\) on
		\(\{V_b'(U_t^\pi)<1\}\) almost everywhere.
		
		{\bf Step 3: The indifference set \(\{V_b'=1\}\) is finite.}
	By the global derivative conditions \eqref{hjbv},
		the feedback law \(x\mapsto K\mathbf 1_{\{V_b'(x)<1\}}\) coincides
		with the rule of \(\pi_b\) outside the indifference set
		\(\{V_b'=1\}\): on \((0,b]\setminus\{V_b'=1\}\) one has \(V_b'>1\),
		where the law prescribes the rate \(0\), and on
		\((b,+\infty)\setminus\{V_b'=1\}\) one has \(V_b'<1\), where it
		prescribes the rate \(K\).  It remains to show that the
		indifference set is finite, so that it is visited for zero time.
		Indeed, for \(b>0\) the smooth-pasting identity \(V_b'(b)=1\) from
		\eqref{v'} reduces the derivative formulas of Corollary \ref{cor}
		to the ratios \(g'(x)/g'(b)\), \((g_K^-)'(x)/(g_K^-)'(b)\), and
\((\varphi_K^{2\,\prime}(x) /\varphi_K^{2\,\prime}(b))\)	 on the
		respective subintervals, with
		\(g'(x)/g'(b)=\psi_1'(x)/\psi_1'(b)\)
whenever \(x\leq a\) and \(b\leq a\) by Remark
		\ref{rm0};
	for \(b=0\), \(V_0'\) is proportional to
		\((g_K^-)'\).
Split \((0,+\infty)\) at \(a\), \(b\), and at the inflection points \(a_1\) and \(x_0\) of \(g\) (whenever they lie in \((0,+\infty)\); Lemma \ref{lem2.4}) and \(\widehat{x}_0\) of \(g_K^-\) (whenever it lies in \((0,a)\); Lemma \ref{lem2.1}). On each of the finitely many resulting open intervals, \(g'\) and \((g_K^-)'\) are strictly monotone by Lemmas \ref{lem2.1} and \ref{lem2.4}, and the exponential is strictly decreasing; hence on each interval the level \(1\) is attained at most once, so the indifference set is finite.
		
		{\bf Step 4: Uniqueness.}
		Since the volatility of \(U^\pi\) is bounded away from zero, the
		occupation density formula implies that \(U^\pi\) spends zero
		Lebesgue time in the finite set \(\{V_b'=1\}\), \(\mathbb
		P_x\)-almost surely.  Step 2 therefore forces
		\(l_t^\pi=K\mathbf 1_{\{V_b'(U_t^\pi)<1\}}\) for almost every
		\(t<\tau_0^\pi\).  As dividend payments are absolutely continuous
		in time, the rate on the remaining null time set affects neither
		the controlled surplus nor the payoff, so every optimal strategy
		coincides, for almost
		every \((t,\omega)\) before ruin, with the feedback strategy
		\(v^*(x)=K\mathbf 1_{\{V_b'(x)<1\}}\), which is admissible and
		agrees with \(\pi_b\) outside a finite set by Step 3; by pathwise uniqueness of the
		threshold diffusion \eqref{surplus} on \((0,+\infty)\) the stopped surplus and stopped cumulative
		dividend processes of any two optimal strategies are then indistinguishable.
	 Finally, suppose that
		\(\pi_{b_1}\) and \(\pi_{b_2}\) were both optimal with
		\(b_1<b_2\).  Then \(V_{b_1}=V=V_{b_2}\), so both rate processes
		must coincide almost everywhere with
		\(K\mathbf 1_{\{V'(U_t)<1\}}\) along their respective
		trajectories.  For \(x\in(b_1,b_2)\), however,
		\(V'(x)=V_{b_1}'(x)<1\) outside a finite set, so the prescribed
		rate is \(K\), whereas \(\pi_{b_2}\) pays nothing until the
		surplus first exceeds \(b_2\); started from \(x\), this waiting
		period is almost surely positive and the surplus spends a
		positive amount of time outside the finite indifference set, a
		contradiction.  Hence at most one single-threshold
		strategy is optimal.
	\end{proof}

\smallskip	
Put
\(
	\Delta:=\min\bigl\{(g_K^-)'(0),(g_K^-)'(a)\bigr\}.
\)
By Lemma \ref{lem2.1}, the minimum of \((g_K^-)'\) on
\([0,+\infty)\) is attained at either \(0\) or \(a\); hence
\(	(g_K^-)'(x)\geq \Delta, 
\) for \(x\geq0.\)
The following lemma gives a necessary and sufficient condition for the zero-threshold strategy \(\pi_0\) to be optimal; the result is proved as Theorem 3.10 of the companion paper \cite{gaozhou}.  For the reader's convenience, a short proof in the notation of the present paper is included in Appendix \ref{apd7}.
	
\begin{lemma}\label{pro:pi0}
	The zero-threshold strategy \(\pi_0\) is optimal if and only if
	\begin{equation}\label{Delta0}
		\Delta\geq-\frac{q}{K}g_K^-(0).
	\end{equation}
In this case, Proposition \ref{pro:unique} with
	\(b=0\) shows that \(\pi_0\) is the unique optimal strategy
in the almost-everywhere sense of
	the dividend rate.
\end{lemma}

By Lemma \ref{pro:pi0} and Proposition \ref{pro:unique}, a positive single
threshold can be optimal only in the parameter regime
\begin{equation}\label{Delta-positive}
	\Delta<-\frac{q}{K}g_K^-(0).
\end{equation}
We therefore search for the optimal threshold among the local candidate thresholds
within this regime.
The root analysis below, however, is purely analytic and does not rely on
\eqref{Delta-positive}: it classifies
all local roots of the switching equations, including parameter regimes in which \eqref{Delta-positive}
fails; such roots are then irrelevant for optimality, see Remark \ref{rm:table1-qualification} below.

By Corollary \ref{cor}, equation \eqref{v'} is equivalent to the scalar equation \eqref{v'=1} when $0<b\le a$, and to \eqref{v'=1-above} when $b>a$.\footnote{Equation \eqref{v'=1-above} is exactly the contact condition (3.17) of Theorem 3.11 in \cite{gaozhou}, written in the present notation with $K$ in place of $M$, and \eqref{v'=1} is its analogue for a threshold below the interface $a$.}
The analysis below turns these scalar equations into explicit existence, uniqueness, and multiplicity criteria, and the record-minimum tests of this section refine the global inequalities (3.18) of \cite{gaozhou} into verifiable conditions on the candidate roots.

Let \(H(0)\) and \(G(a)\) denote the continuous endpoint values of $H$ and $G$; then
\begin{align}\label{H0}
	H(0)=-\frac{g_K^-(0)}{(g_K^-)'(0)},\qquad
G(a)=\frac{\mathrm e^{\delta_1^-a}-\mathrm e^{-\delta_1^+a}}
	{\delta_1^-\mathrm e^{\delta_1^-a}
	+\delta_1^+\mathrm e^{-\delta_1^+a}}
	+\frac{1}{\delta_2^{K+}}=	H(a).
\end{align}
For $0<b<a$, differentiating \(H\) and using the ODEs satisfied by \(\psi_1\) and
\(g_K^-\), we obtain
\begin{align}
	\frac{\sigma_1^2}{2}H'(b)
	&=\frac{\sigma_1^2}{2}\left[
	\frac{g_K^-(b)(g_K^-)''(b)}{((g_K^-)'(b))^2}
	-\frac{\psi_1(b)\psi_1''(b)}{(\psi_1'(b))^2}\right]\nonumber \\
	&=\frac{g_{K}^{-}(b)\,\left( qg_{K}^{-}(b)-(\mu_1-K)g_{K}^{-\prime}(b)\right) }{\bigl(g_{K}^{-\prime}(b))^{2}}
	-\frac{\psi_1(b)\,\left( q\psi_1(b)-\mu_1\psi_1^{\prime}(b)\right)}{\bigl(\psi_1'(b)\bigr)^{2}} \nonumber \\
	&=\frac{H(b)}{g_{K}^{-\prime}(b)}\Bigl((\mu_1-K)g_{K}^{-\prime}(b)-q\,g_{K}^{-}(b)\Bigr)
	+\frac{\psi_1(b)}{\psi_1'(b)}\bigl(K-qH(b)\bigr)  \nonumber\\
	&=-\frac{H(b)}{(g_K^-)'(b)}
	\frac{\sigma_1^2}{2}(g_K^-)''(b)
	+\frac{\psi_1(b)}{\psi_1'(b)}
	\bigl(K-qH(b)\bigr), \label{Hprime}\\
	&=-\frac{H(b)}{\psi_1'(b)}
	\frac{\sigma_1^2}{2}\psi_1''(b)
	+\frac{g_K^-(b)}{(g_K^-)'(b)}
	\bigl(K-qH(b)\bigr). \label{Hprime-alt}
\end{align}

\begin{remark}\label{rm1}
If \(c\in(0,a)\) is an interior solution of \(H(c)=K/q\),
	then \eqref{Hprime} gives
	\begin{equation}\label{Hroot}
		\frac{\sigma_1^2}{2}H'(c)
		=
		-\frac Kq\,
		\frac{\frac{\sigma_1^2}{2}(g_K^-)''(c)}
		{(g_K^-)'(c)},
	\end{equation}
which shows that \(H'(c)\) has the same sign as \((g_K^-)''(c)\). Hence
	roots are upward crossings on intervals where \(g_K^-\) is strictly
	convex and downward crossings on intervals where it is strictly
	concave. At a zero-curvature endpoint, the crossing degenerates and
	its local behavior is determined by the second-order expansion.
\end{remark}

\begin{proposition}\label{pro4.1}
		Assume \(\theta\geq0\).  The switching
		equation
		\begin{equation}\label{eq1}
			H(b)=\frac{K}{q},\quad 0<b\leq a,
		\end{equation}
		has a solution if and only if
	\(H(0)<K/q\leq H(a)\); whenever it
		exists, the solution is unique and we denote this solution by \(b_H\).
		Moreover, if the inflection point \(a_1\) of \(\psi_1\)
		satisfies \(0<a_1\leq a\),
		then \(H(a_1)\geq K/q\), and
		hence \(b_H\in(0,a_1]\)  whenever the solution exists.
\end{proposition}

\begin{proof}
		If \(H(0)<K/q\leq H(a)\), then the continuity of \(H\) and
	the intermediate value theorem imply that there exists \(b\in(0,a]\)
	such that
	$
	H(b)=\frac Kq.
	$
	
For \(\theta\geq0\), Lemma \ref{lem2.1} implies that 
	$	g_K^-(b)>0,\ 
	(g_K^-)'(b)<0,  \  (g_K^-)''(b)>0,$ for $b<a$. 
	If \(c\in(0,a)\) is an interior solution of \(H(c)=K/q\),
	then \eqref{Hroot} gives
	\begin{equation}\label{Hroot2}
		\frac{\sigma_1^2}{2}H'(c)
		=
		-\frac Kq\,
		\frac{\frac{\sigma_1^2}{2}(g_K^-)''(c)}
		{(g_K^-)'(c)}
		>0.
	\end{equation}
	Thus every interior solution of \(H=K/q\) is a strict upward crossing.

We first prove that a solution of \eqref{eq1}, if it exists, is unique (Step 1), and then prove the necessity of the existence condition (Step 2).

{\bf Step 1: Uniqueness.}
Suppose that there were two solutions
$
0<b_1<b_2\leq a.
$
At the first solution \(b_1\), the crossing property \eqref{Hroot2}
gives \(H'(b_1)>0\).  Hence
$
H(b)>\frac Kq
$
for all \(b>b_1\) sufficiently close to \(b_1\).

If \(b_2<a\), then \(H\) must return from above \(K/q\) to \(K/q\)
somewhere in \((b_1,b_2]\).  Let \(c\in(b_1,b_2]\) be the first such
return point.  Then \(H(c)=K/q\) and \(H(b)>K/q\) immediately to the
left of \(c\), so \(H'(c)\leq0\).  This contradicts \eqref{Hroot2}.

It remains to consider the endpoint case \(b_2=a\).  We show that a
root at \(a\) is always approached from below.  Indeed, if
\(H(a)=K/q\), then \eqref{theta} and \eqref{Hprime} give
\[
\frac{\sigma_1^2}{2}H'(a-)
=
-\frac Kq\,
\frac{\frac{\sigma_1^2}{2}\theta}
{(g_K^-)'(a)}.
\]
Since \((g_K^-)'(a)<0\), we have \(H'(a-)>0\) when \(\theta>0\), so
\(H(b)<K/q\) for \(b<a\) sufficiently close to \(a\).

If \(\theta=0\), then \(H'(a-)=0\).  Using
\begin{equation}\label{hbdao}
	H'(b)
	=
	\frac{g_K^-(b)(g_K^-)''(b)}{((g_K^-)'(b))^2}
	-
	\frac{\psi_1(b)\psi_1''(b)}{(\psi_1'(b))^2},
\end{equation}
together with \((g_K^-)''(a-)=\theta=0\), we obtain
\(\psi_1''(a)=0\).  Differentiating \(H'\) and evaluating at \(a\)
then gives
\[
H''(a-)
=
\frac{g_K^-(a)(g_K^-)'''(a-)}
{((g_K^-)'(a))^2}
-
\frac{\psi_1(a)\psi_1'''(a)}
{(\psi_1'(a))^2}
<0.
\]
Indeed, \eqref{3dao} gives \(\psi_1'''>0\). Moreover, it follows from \eqref{gktwo} that \(\theta=0\) implies \(c_-^K<0\). Since \(1-c_-^K>0\), we therefore obtain
\[
(g_K^-)'''(a-)
=
c_-^K(\delta_1^{K-})^3
-
(1-c_-^K)(\delta_1^{K+})^3
<0.
\]
Hence, when
\(\theta=0\), the endpoint \(a\) is a strict one-sided local maximum
of \(H\), and again \(H(b)<K/q\) for \(b<a\) sufficiently close to
\(a\).

Therefore, whether \(\theta>0\) or \(\theta=0\), an endpoint root at
\(a\) is approached from below.  If an earlier root \(b_1<a\)
existed, then \(H\) would be strictly above \(K/q\) immediately after
\(b_1\), but strictly below \(K/q\) immediately before \(a\).
Consequently, \(H\) would have to cross \(K/q\) downward at some
interior point \(c\in(b_1,a)\).  At such a point one would have
\(H'(c)\leq0\), contradicting \eqref{Hroot2}.  This proves
uniqueness.

{\bf Step 2: Necessity of \(H(0)<K/q\leq H(a)\).}
	Suppose that a solution exists but \(H(a)<K/q\).  Let
	\(r\in(0,a]\) be such that \(H(r)=K/q\).  Since \(H(a)<K/q\),
	continuity implies that there exists \(y\in(r,a)\) with
	$
	H(y)<\frac Kq.
	$
	Define
	\[
	c:=\inf\left\{t\in[r,y]:H(t)<\frac Kq\right\}.
	\]
	By continuity, \(c\in(0,a)\), \(H(c)=K/q\), and \(H(t)<K/q\)
	immediately to the right of \(c\).  Therefore \(H'(c)\leq0\).  This
	contradicts the strict upward-crossing property \eqref{Hroot2}.
	Hence, if a solution exists, one must have
	\[
	H(a)\geq\frac Kq.
	\]

	Suppose that \eqref{eq1} has a solution but \(H(0)\geq K/q\). If \(H(0)=K/q\), then \eqref{Hroot}
	extends continuously to \(c=0\) and gives
	\(\frac{\sigma_1^2}{2}H'(0+)=-\frac{K}{q}\frac{\frac{\sigma_1^2}{2}(g_K^-)''(0)}{(g_K^-)'(0)}>0\),	
	 thus \(H>K/q\) immediately
	to the right of \(0\). The same holds trivially if \(H(0)>K/q\). Let \(c\in(0,a]\) be the smallest
	solution of \(H=K/q\) in \((0,a]\), so that \(H>K/q\) on \((0,c)\). If \(c<a\), this forces
	\(H'(c)\leq0\), contradicting the strict upward-crossing property \eqref{Hroot2}. If \(c=a\), the
	endpoint analysis of Step 1 shows that a root at \(a\) is approached from below, so \(H\) must cross
	\(K/q\) downward at some interior point of \((0,a)\), again contradicting \eqref{Hroot2}. Hence a
	solution can exist only if \(H(0)<K/q\).
	
 In summary,	we have proved that \eqref{eq1} has a solution if and only if
\(H(0)<K/q\leq H(a)\).

	{\bf Step 3: Location relative to the inflection point of
		\(\psi_1\).}
		It follows from Lemmas \ref{lem2.1} and \ref{lem2.2} that	for \(0<b\le a\), we have
$
	\psi_1(b)>0,\ 
	\psi_1'(b)>0,\ 
g_K^-(b)>0,\ 
(g_K^-)'(b)<0.	$
	Consequently,
	\[
	H(b)
	=\frac{\psi_1(b)}{\psi_1'(b)}
	-\frac{g_K^-(b)}{(g_K^-)'(b)}
	>0,
	\qquad 0<b\le a.
	\]
	Because \(\theta\geq0\), Lemma \ref{lem2.1} gives
$	(g_K^-)''(b)>0,$ for $0<b<a.$
	Hence  \eqref{Hprime} implies
	\begin{equation}\label{H-below-increasing}
		\frac{\sigma_1^2}{2}H'(b)
		\geq
		\frac{\psi_1(b)}{\psi_1'(b)}
		\bigl(K-qH(b)\bigr).
	\end{equation}
	In particular, $H'(b)>0$ whenever $H(b)<\frac Kq,$ for $ 0<b<a.$

Moreover, if \(0<a_1\leq a\), then
	\(\psi_1''(a_1)=0\).  Combining
	\eqref{H-below-increasing} with \eqref{Hprime-alt} at
	\(a_1\) gives
	\[
	\left(\frac{g_K^-(a_1)}{(g_K^-)'(a_1)}
	-\frac{\psi_1(a_1)}{\psi_1'(a_1)}\right)
	\bigl(K-qH(a_1)\bigr)\geq0.
	\]
	The first factor equals \(-H(a_1)<0\); hence
	\(H(a_1)\geq K/q\). 
	Together with the condition
	\(H(0)<K/q\) and continuity, this shows that
	\eqref{eq1} has a solution in \((0,a_1]\).  By uniqueness,
	this is the same solution characterized above.
\end{proof}

\begin{proposition}\label{pro42}
	Assume 
	\(\theta<0\) and
	\(\widehat{x}_0\leq0\). Then every interior solution of \eqref{eq1} is a strict downward crossing, and the following complete classification holds:
	\begin{enumerate}
		\item[\rm (i)] If \(H(0)\leq K/q\), then \eqref{eq1} has no solution in \((0,a]\).
		\item[\rm (ii)] If \(H(0)>K/q\), then \eqref{eq1} has a solution in \((0,a]\) if and only if \(H(a)\leq K/q\); whenever it exists, the solution is unique and is denoted by \(b_H\).
	\end{enumerate}
\end{proposition}

\begin{proof}
Since $g_K^-$ satisfies the  ODE \eqref{ode1}, we have
	\begin{equation*}
q g_K^-(0)=		\frac{\sigma_1^2}{2} g_K^{-\prime \prime }(0) +(\mu_1-K )g_K^{-\prime }(0).
	\end{equation*}
It follows from \eqref{H0} that 	
	\begin{equation}\label{39}
		q H(0) = -\frac{\sigma_1^2 g_K^{-\prime \prime }(0)}{2g_K^{- \prime }(0)}+K - \mu_1
	\end{equation}
	Since $\theta<0$ and $\widehat{x}_0\le 0$, by Lemma \ref{lem2.1},  $g_K^{-\prime \prime }(x)<0$ for $x\in(\widehat{x}_0,a)$ and, by continuity, $g_K^{-\prime \prime }(0) \le 0$. 
Since $(g_K^-)'(0)<0$, the first term on the right-hand side of \eqref{39} is nonpositive, and it follows that
\begin{equation}\label{h0}
	H(0) \le \frac{K - \mu_1}{q} .
\end{equation}
Moreover, since \(g_K^-\) is strictly concave on \((0,a]\), Remark \ref{rm1} shows that every interior solution of \eqref{eq1} is a strict downward crossing; hence \eqref{eq1} has at most one solution in \((0,a]\).

(i) Suppose that \(H(0)\leq K/q\). If \(H(0)=K/q\), then \eqref{Hroot} extends continuously to \(c=0\) and gives \(H'(0+)\leq0\), so that \(H\leq K/q\) immediately to the right of \(0\), and any subsequent solution of \eqref{eq1} would have to be an upward crossing, which is impossible. If \(H(0)<K/q\), suppose that a solution existed and let \(b^*>0\) be the first point at which
\(H\) reaches \(K/q\).  Then \(b^*\) is an upward crossing, which is impossible. 
Hence in case {\rm(i)} \eqref{eq1} has no solution in \((0,a]\).

(ii) Suppose that \(H(0)>K/q\). If \(H(a)\leq K/q\), continuity yields a solution of \eqref{eq1} in \((0,a]\), which is unique by the downward-crossing property. Conversely, if a solution exists, then it is either a strict downward crossing in \((0,a)\), after which \(H<K/q\) and \(H\) can never return to the level \(K/q\) at \(b=a\), or it lies at the endpoint \(a\); in both subcases \(H(a)\leq K/q\).
\end{proof}

\begin{remark}\label{rm:pro42-redundancy}
Under the hypotheses of Proposition \ref{pro42}, if in addition \(\mu_1>0\), then \(H(0)\leq(K-\mu_1)/q<K/q\) by \eqref{h0}, so case {\rm(i)} applies and \eqref{eq1} has no solution in \((0,a]\).
	
		Condition \eqref{Delta-positive} is in fact implied by the hypotheses of
	Proposition \ref{pro42} together with \(H(0)<K/q\).  Indeed, under \(\theta<0\) and
	\(\widehat{x}_0\leq0\), the derivative \((g_K^-)'\) is strictly decreasing
	on \((0,a)\), so that \(\Delta=(g_K^-)'(a)<(g_K^-)'(0)\); since, by \eqref{H0}, \(H(0)<K/q\)
	is equivalent to \((g_K^-)'(0)<-(q/K)g_K^-(0)\), it follows that
	\(\Delta<-(q/K)g_K^-(0)\), which is \eqref{Delta-positive}.
\end{remark}

\begin{proposition}\label{pro43}
		Assume 
		\(\theta<0\) and
		\(0<\widehat{x}_0<a\).  Then the solutions of \eqref{eq1} are
		completely classified as follows:
		\begin{enumerate}
			\item[\rm (i)] If $H(\widehat{x}_0)<\frac{K}{q}$, then \eqref{eq1} has no solution in \((0,a]\).

			\item[\rm (ii)] If $H(\widehat{x}_0)=\frac{K}{q}$, then \(\widehat{x}_0\) is the unique solution of \eqref{eq1} in \((0,a]\).

			\item[\rm (iii)] If $H(\widehat{x}_0)>\frac{K}{q}$, then \eqref{eq1} has a  solution in \((0,\widehat{x}_0)\) if and only if $H(0)<\frac{K}{q}$.
			Whenever it exists, this solution is unique in \((0,\widehat{x}_0)\) and is denoted by
			\(b_H^-\).
			
			\item[\rm (iv)] If $H(\widehat{x}_0)>\frac{K}{q}$, then \eqref{eq1} has a solution in \((\widehat{x}_0,a]\) if and only if $H(a)\leq\frac{K}{q}$.
			Whenever it exists, this solution is unique in \((\widehat{x}_0,a]\) and is denoted by
			\(b_H^+\); moreover, \(b_H^+=a\) if and only if
			\(H(a)=K/q\).  
			
	\item[\rm (v)]	When
			\(H(\widehat{x}_0)>K/q\), equation \eqref{eq1} has exactly two
			solutions if and only if
	\begin{equation*}	
				H(0)<\frac{K}{q}
			\qquad\text{and}\qquad
			H(a)\leq\frac{K}{q}.
	\end{equation*}
		\end{enumerate}
\end{proposition}

\begin{proof}
		By Lemma \ref{lem2.1}, \(g_K^-\) is strictly convex on
		\((-\infty,\widehat{x}_0)\) and strictly concave on
		\((\widehat{x}_0,a]\).  Let \(c\in(0,a)\setminus\{\widehat{x}_0\}\)
	be a root of \(H(c)=K/q\).  
By Remark \ref{rm1}, every root on
		\((0,\widehat{x}_0)\) is an upward crossing, whereas every root on
		\((\widehat{x}_0,a)\) is a downward crossing.  
Consequently, there is at most one root on each branch.

	We prove cases (i)--(iv) separately; case (v) then follows from cases (iii) and (iv).

	 (i) \(H(\widehat{x}_0)<K/q\).
		There is no root on the convex branch \((0,\widehat{x}_0)\).
		Indeed, if \(H(0)> K/q\), a root would have to be a downward
		crossing, contradicting the convex-branch crossing property.  When
		\(H(0)=K/q\), the root identity at \(0\) gives \(H'(0)>0\), so the
		same conclusion applies.  If \(H(0)<K/q\), an upward-crossing root
		would leave \(H\) above \(K/q\), and a subsequent downward crossing
		would be required to satisfy \(H(\widehat{x}_0)<K/q\), again a
		contradiction.  On the concave branch, \(H\) starts below \(K/q\) at
		\(\widehat{x}_0\), so any root in \((\widehat{x}_0,a]\) would have
		to be an upward crossing, which is impossible.  Hence \eqref{eq1}
		has no solution in \((0,a]\).

 (ii) \(H(\widehat{x}_0)=K/q\).
		The point \(\widehat{x}_0\) is a root by assumption. 
Since \((g_K^-)''(\widehat{x}_0)=0\), the root identity \eqref{Hroot} gives
\(H'(\widehat{x}_0)=0\).  

On the other hand, evaluating \eqref{hbdao} at $b=\widehat{x}_0$ and using $(g_K^-)''(\widehat{x}_0)=0$, we obtain $\psi_1''(\widehat{x}_0)=0$.
Moreover,
\[
\begin{aligned}
	(g_K^-)'''(\widehat{x}_0)
	={}&
	c_-^K(\delta_1^{K-})^3
	e^{\delta_1^{K-}(\widehat{x}_0-a)}
	-
	(1-c_-^K)(\delta_1^{K+})^3
	e^{-\delta_1^{K+}(\widehat{x}_0-a)}\\
	={}&
	-(1-c_-^K)(\delta_1^{K+})^2
	(\delta_1^{K-}+\delta_1^{K+})
	e^{-\delta_1^{K+}(\widehat{x}_0-a)}<0
\end{aligned}
\] 
and \(\psi_1'''(\widehat{x}_0)>0\) (by \eqref{3dao}), we then obtain
\[
H''(\widehat{x}_0)
=
\frac{g_K^-(\widehat{x}_0)(g_K^-)'''(\widehat{x}_0)}
{((g_K^-)'(\widehat{x}_0))^2}
-
\frac{\psi_1(\widehat{x}_0)\psi_1'''(\widehat{x}_0)}
{(\psi_1'(\widehat{x}_0))^2}
<0.
\]
Thus, when \(H(\widehat{x}_0)=K/q\), the point
\(\widehat{x}_0\) is a strict local maximum of \(H\); in particular,
\(H<K/q\) immediately on both sides of \(\widehat{x}_0\).				
		If there were an earlier root on the
		convex branch, then after that upward crossing \(H\) would be above
		\(K/q\), and a subsequent downward crossing would be required before
		\(\widehat{x}_0\), a contradiction.  Similarly, since \(H<K/q\)
		immediately to the right of \(\widehat{x}_0\), any root on the
		concave branch would first require an upward crossing, which is
		impossible.  Therefore \(\widehat{x}_0\) is the unique solution.

(iii) \(H(\widehat{x}_0)>K/q\), the left branch.
		If \(H(0)<K/q\), continuity gives a root in
		\((0,\widehat{x}_0)\), and the upward-crossing property gives
		uniqueness.  Conversely, suppose that a root exists.  If
		\(H(0)>K/q\), then the first root would have to be a downward
		crossing, contradicting the convex-branch property.  If
		\(H(0)=K/q\), the root identity at \(0\) gives \(H'(0)>0\), so
		\(H>K/q\) immediately to the right of \(0\), and the same argument
		applies.  Hence a left-branch root exists if and only if
		\(H(0)<K/q\).

(iv) \(H(\widehat{x}_0)>K/q\), the right branch.
		If \(H(a)\leq K/q\), continuity gives a root in
		\((\widehat{x}_0,a]\); it lies in the open interval when
		\(H(a)<K/q\) and equals \(a\) when \(H(a)=K/q\).  The
		downward-crossing property gives uniqueness.  Conversely, if
		\(H(a)>K/q\), any root on the concave branch would be a downward
		crossing, after which \(H\) would lie below \(K/q\).  Returning to
		the terminal value \(H(a)>K/q\) would then require an upward
		crossing, which is impossible.  Thus a right-branch root exists if
		and only if \(H(a)\leq K/q\).
		
\end{proof}

\begin{proposition}\label{pro4.4}
	Equation
	\begin{equation}\label{eq2}
		G(b)=\frac{K}{q},\quad b>a,
	\end{equation}
	has a solution if and only if \(H(a)<K/q\).  Whenever it exists,
	the solution \(b_G\in(a,+\infty)\) is unique.
\end{proposition}

\begin{proof}
For $b>a$, recalling the definition \eqref{fai2} of $\varphi_K^2$, we have
	\[ G(b) = \frac{g(b)}{g'(b)} + \frac{1}{\delta_2^{K+}}. \] 
	Since the solution $g(b)$ satisfies ODE \eqref{ode1} with $K=0$ for $b > a$, it can be explicitly written as a linear combination of the two exponentials
\( g(b) = C_1 \mathrm{e}^{\delta_2^{-}(b-a)} + C_2 \mathrm{e}^{-\delta_2^{+}(b-a)}. \)
Thus,	\begin{align*}
	G'(b)
	=\frac{(g'(b))^2-g(b)g''(b)}{(g'(b))^2}
	=\frac{-C_1C_2(\delta_2^-+\delta_2^+)^2
		\mathrm e^{(\delta_2^--\delta_2^+)(b-a)}}{(g'(b))^2},
\end{align*}
which implies \(G'(b)\) has a constant sign on $b>a$, that is, \(G\) is either strictly increasing, strictly decreasing, or constant on \((a,+\infty)\).

Observe that
\begin{align*}
	G(+\infty)
	:=\lim_{b\to+\infty}G(b)
	=\frac{1}{\delta_2^-}+\frac{1}{\delta_2^{K+}}=\frac{\sqrt{2q\sigma_2^2+\mu_2^2}+\mu_2}{2q}
	+\frac{\sqrt{2q\sigma_2^2+(\mu_2-K)^2}-\mu_2+K}{2q}
	>\frac{K}{q},
\end{align*}
where the last inequality holds since 
the numerator exceeds \(|\mu_2|+\mu_2+|\mu_2-K|-\mu_2+K\geq2K\).
A solution of \eqref{eq2} can exist only when \(G\) is strictly increasing and \(G(a)=H(a)<K/q\).  Conversely, if \(H(a)=G(a)<K/q\), then \(G\) is necessarily strictly increasing,
 and the intermediate value theorem yields a solution \(b_G\in(a,+\infty)\) of \eqref{eq2}, which is unique by strict monotonicity.
\end{proof}

\smallskip
Define the sets of candidate thresholds
\[
	\mathcal B_H:=\left\{b\in(0,a]:H(b)=\frac{K}{q}\right\},
	\quad
	\mathcal B_G:=\left\{b\in(a,+\infty):G(b)=\frac{K}{q}\right\}.
\]
Their elements solve \(V_b'(b)=1\).  This local
switching condition is only a smooth-pasting requirement at the
threshold; it does not by itself imply the global HJB inequalities
\eqref{hjbv}, and the question of which candidate is optimal is
settled only by the record-minimum tests developed below.
Table \ref{tab:existence-positive-candidates} summarizes Propositions \ref{pro4.1}--\ref{pro4.4}. 
Panel A characterizes the optimality of \(\pi_0\).  Panels B
and C list positive candidate thresholds solving the local
switching equation \(V_b'(b)=1\); their global optimality is
determined by the admissibility conditions developed below.
When \(0<\widehat{x}_0<a\), the candidate-root set
\(\mathcal B_H\) is the union of the candidates from the
corresponding rows of Panel B, so it may contain zero, one,
or two roots. Excluding the separately treated zero threshold, the local switching
equation has at most three positive candidate roots over the entire
admissible threshold range \((0,+\infty)\): \(b_H^-\), \(b_H^+\),
and \(b_G\).
\begin{remark}\label{rm:table1-qualification}
	Panel B of Table \ref{tab:existence-positive-candidates} lists all positive roots of
	the local switching equation on \((0,a]\), without imposing \eqref{Delta-positive}. If
	\eqref{Delta-positive} fails, so that \(\pi_0\) is optimal by Lemma \ref{pro:pi0}, such roots may
	still exist; they are then irrelevant for optimality because they fail the global tests of Table
	\ref{tab:global-HJB-criteria}, whose zero-threshold row already identifies the correct optimum. For
	example, with \(q=K=a=1\), \((\mu_1,\sigma_1)=(1/4,1)\) and \((\mu_2,\sigma_2)=(1,1/4)\), one has
	\(\theta<0\), \(\widehat{x}_0=0.5246\in(0,a)\), \(H(0)=1.0742>K/q=1\), \(H(\widehat{x}_0)=1.2490\)
	and \(H(a)=0.9130\), so the fifth row of Panel B yields the root \(b_H^+=0.9054\), while
	\(\Delta+(q/K)g_K^-(0)=0.0565>0\); hence \eqref{Delta-positive} fails and \(\pi_0\) is optimal.
\end{remark}

\begin{table}[H]
	\centering
	\small
	\renewcommand{\arraystretch}{1.35}
	\caption{Optimality of the zero threshold and existence of positive candidate thresholds}
	\label{tab:existence-positive-candidates}
	\begin{tabularx}{\textwidth}{
			@{}
			>{\centering\arraybackslash}p{0.25\textwidth}
			>{\centering\arraybackslash}p{0.16\textwidth}
			Y
			>{\centering\arraybackslash}p{0.17\textwidth}
			@{}}
		\toprule
		Parameter regime & Candidate interval
		& Necessary and sufficient condition
		& Candidate threshold\\
		\midrule
		
		\multicolumn{4}{@{}l}{
			\emph{Panel A. Zero-threshold optimality:
				}
		}\\[0.5ex]
		\(\Delta\geq-\frac{q}{K}\,g_K^-(0)\)
		& \(b=0\)
		& \(\Delta\geq-\frac{q}{K}\,g_K^-(0)\)
		& \(\{0\}\)
		\\
		\midrule
		
		\multicolumn{4}{@{}l}{
			\emph{Panel B. Positive candidate thresholds
				\(b\in(0,a]\):}
		}\\[0.5ex]
		\(\theta\geq0\)
		& \((0,a]\)
		& \(H(0)<K/q\leq H(a)\)
		& \(\{b_H\}\)
		\\
		\(\theta<0,\ \widehat{x}_0\leq0\)
		& \((0,a]\)
		& \(H(0)>K/q\geq H(a)\) (never if \(\mu_1>0\))
		& \(\{b_H\}\)
		\\
		\(\theta<0,\ 0<\widehat{x}_0<a\)
		& \((0,a]\)
		& 	\(H(\widehat{x}_0)=K/q\)
		& \(\{\widehat{x}_0\}\)
			\\
		\(\theta<0,\ 0<\widehat{x}_0<a\)
		& \((0,\widehat{x}_0)\)
		& \(H(0)<K/q<H(\widehat{x}_0)\)
		& \(\{b_H^-\}\)
		\\
		\(\theta<0,\ 0<\widehat{x}_0<a\)
		& \((\widehat{x}_0,a]\)
		& \(H(\widehat{x}_0)>K/q\geq H(a)\)
		& \(\{b_H^+\}\)
		\\
		\midrule
		
		\multicolumn{4}{@{}l}{
			\emph{Panel C. Positive candidate thresholds
				\(b\in(a,+\infty)\):}
		}\\[0.5ex]
		All parameter regimes
		& \((a,+\infty)\)
		& \(H(a)<K/q\)
		& \(\{b_G\}\)
		\\
		\bottomrule
	\end{tabularx}
\end{table}

We next determine which candidate roots satisfy the global HJB	inequalities \eqref{hjbv}. 
Since \(b\) is a candidate threshold, the switching condition
\eqref{v'} holds, namely \(V_b'(b)=1\).  Because \(V_b\) is
continuously differentiable at \(b\), evaluating the left and right
derivatives at \(b\) yields
\[
C_1(b)\psi_1'(b)=
C_2(b)(g_K^-)'(b)=1, \quad  0<b\leq a,
\]
	\[
D_1(b)g'(b)=
D_2(b)\varphi_K^{2\,\prime}(b)=1, \quad  b>a.
\]
Here \(\psi_1'(b)>0\), \((g_K^-)'(b)<0\), \(g'(b)>0\) and
\(\varphi_K^{2\,\prime}(b)<0\), so all denominators
are nonzero.  Hence
\[
C_1(b)=\frac{1}{\psi_1'(b)},
\qquad
C_2(b)=\frac{1}{(g_K^-)'(b)},\qquad
D_1(b)=\frac{1}{g'(b)},
\qquad
D_2(b)=\frac{1}{\varphi_K^{2\,\prime}(b)}.
\]
Substitution into the derivative formulas in Corollary \ref{cor} and Remark \ref{rm0}  gives
	\[
	V_b'(x)=
	\begin{cases}
		\dfrac{\psi_1'(x)}{\psi_1'(b)}
		=\dfrac{g'(x)}{g'(b)}, & 0\leq x\leq b,\ 0<b\leq a,\\[4pt]
		\dfrac{(g_K^-)'(x)}{(g_K^-)'(b)}, & x>b,\ 0<b\leq a,\\[7pt]
			\dfrac{g'(x)}{g'(b)}, &0\leq x\leq b,\ b>a,\\[4pt]
		\mathrm e^{-\delta_2^{K+}(x-b)}, &x>b,\ b>a.
	\end{cases}
	\]
	Since \(g'>0\), the continuation-region inequality
	\(V_b'(x)\geq1\) is equivalent to
	\begin{equation}
		g'(x)\geq g'(b),
		\qquad 0\leq x\leq b.
		\label{g20}
	\end{equation}
	On the other hand, \((g_K^-)'<0\).  Hence for  \(b\in(0,a]\),  the dividend-region
	inequality \(V_b'(x)\leq1\) is equivalent to
	\begin{equation}
		(g_K^-)'(x)\geq(g_K^-)'(b),
		\qquad x>b,
		\label{gk}
	\end{equation}
while the fourth expression never exceeds \(1\), so the dividend-region
inequality holds automatically.  
	Thus a candidate \(b\in(0,a]\) satisfies the global HJB equation
	if and only if both \eqref{g20} and \eqref{gk} hold, while a candidate \(b>a\)
	satisfies the global HJB equation if and only if \eqref{g20} holds.

Define HJB admissibility sets
\begin{align*}
	\mathcal R_g
	:=\left\{b>0:\min_{0\leq x\leq b}g'(x)=g'(b)\right\},\qquad
	\mathcal R_K
	:=\left\{b\in(0,a]:\inf_{x>b}\,(g_K^-)'(x)\geq(g_K^-)'(b)
	\right\}.
\end{align*}

\begin{proposition}\label{pro:Rg}
		The set \(\mathcal R_g\) is given by the following expressions:
		\begin{enumerate}
			\item[\rm (i)] Under Case~{\rm (1)},
$
			\mathcal R_g=(0,a];
$
			
			\item[\rm (ii)] Under Case~{\rm (2)},
	$
			\mathcal R_g=(0,x_0];
$
			
			\item[\rm (iii)] Under Case~{\rm (3)},
$
			\mathcal R_g=(0,0\vee a_1];
$
			
			\item[\rm (iv)] Under Case~{\rm (4)},
$
			\mathcal R_g
			=
			(0,0\vee a_1]
			\cup
			\left\{
			b\in(a,x_0]:g'(b)\leq g'(0\vee a_1)
			\right\}.
$
		\end{enumerate}
\end{proposition}

\begin{proof}
		We now use the monotonicity of \(g'\) implied by Lemma \ref{lem2.4}
		in each case.

		Under Case~{\rm (1)}, \(g'\) is strictly decreasing on \((0,a)\)
		and strictly increasing on \((a,+\infty)\).  Hence
		\[
		\min_{0\leq x\leq b}g'(x)
		=
		\begin{cases}
			g'(b),&0<b\leq a,\\[3pt]
			g'(a),&b>a.
		\end{cases}
		\]
		Therefore every \(b\in(0,a]\) belongs to \(\mathcal R_g\).  If
		\(b>a\), strict monotonicity on \((a,+\infty)\) gives
		\[
		g'(b)>g'(a)=\min_{0\leq x\leq b}g'(x),
		\]
		so \(b\notin\mathcal R_g\).  This proves {\rm (i)}.
		
The same argument applies to Cases~{\rm (2)} and {\rm (3)}.  In
these cases, \(g'\) decreases strictly up to its unique minimizer
\(x_0\) and \(a_1\), respectively, and increases strictly
thereafter.  Hence \(g'(b)\) is a record minimum exactly when \(b\)
does not exceed the corresponding minimizer, which proves
{\rm (ii)} and {\rm (iii)}.

		Under Case~{\rm (4)}, \(g'\) is strictly decreasing on
		\((-\infty,a_1)\), strictly increasing on \((a_1,a)\), strictly
		decreasing on \((a,x_0)\), and strictly increasing on
		\((x_0,+\infty)\), where \(a_1<a<x_0\).  If $a_1>0$, it follows that
		\[
		\min_{0\leq x\leq b}g'(x)
		=
		\begin{cases}
			g'(b),&0<b\leq a_1, \\[3pt]
			g'(a_1),&a_1<b\leq a,\\[3pt]
			\min\{g'(a_1),g'(b)\},&a<b\leq x_0,\\[3pt]
			\min\{g'(a_1),g'(x_0)\},&b>x_0.
		\end{cases}
		\]
		If $a_1\leq0$, it follows that
		\[
		\min_{0\leq x\leq b}g'(x)
		=
		\begin{cases}
			g'(0),&0<b\leq a, \\[3pt]
			\min\{g'(0),g'(b)\},&a<b\leq x_0,\\[3pt]
			\min\{g'(0),g'(x_0)\},&b>x_0.
		\end{cases}
		\]
	Comparison with \(g'(b)\) gives exactly {\rm (iv)}.		
\end{proof}

\begin{proposition}\label{pro:RK}
		The set \(\mathcal R_K\) is given by the following expressions:
		\begin{enumerate}
			\item[\rm (i)] If \(\theta\geq0\), then
$
			\mathcal R_K=(0,a];
$
			
			\item[\rm (ii)] If \(\theta<0\) and
			\(0<\widehat{x}_0<a\), then
$
			\mathcal R_K
			=
			\{a\}
			\cup
			\left\{
			b\in(0,\widehat{x}_0]:
			(g_K^-)'(b)\leq(g_K^-)'(a)
			\right\};
$
			
			\item[\rm (iii)] If \(\theta<0\) and
			\(\widehat{x}_0\leq0\), then
$
			\mathcal R_K=\{a\}.
$
		\end{enumerate}
\end{proposition}

\begin{proof}
		By definition,
		\[
		b\in\mathcal R_K
		\quad\Longleftrightarrow\quad b\in(0,a] \text{ and }
		\inf_{x>b}(g_K^-)'(x)\geq(g_K^-)'(b).
		\]
		We distinguish the three possible shapes of \((g_K^-)'\).
		
	 (i) If \(\theta\geq0\),
		by Lemma \ref{lem2.1} and the \(C^1\)-regularity of \(g_K^-\) at
		\(a\), the derivative \((g_K^-)'\) is increasing on
		\((0,+\infty)\).  Hence, for every \(b\in(0,a]\),
$
		(g_K^-)'(x)\geq(g_K^-)'(b)$
 for every $x>b.
$
		Therefore \(\mathcal R_K=(0,a]\).
		
	(ii) Suppose \(\theta<0\) and \(0<\widehat{x}_0<a\).
		By Lemma \ref{lem2.1}, \((g_K^-)'\) is strictly increasing on
		\((0,\widehat{x}_0)\), strictly decreasing on
		\((\widehat{x}_0,a)\), and strictly increasing again on
		\((a,+\infty)\).  Consequently,
		\[
		\inf_{x>b}(g_K^-)'(x)
		=
		\begin{cases}
			\min\left\{(g_K^-)'(b),(g_K^-)'(a)\right\},
			&0<b\leq\widehat{x}_0,\\[4pt]
			(g_K^-)'(a),
			&\widehat{x}_0<b\leq a.
		\end{cases}
		\]
			For \(0<b\leq\widehat{x}_0\), it follows that
		\[
		b\in\mathcal R_K
		\quad\Longleftrightarrow\quad
		(g_K^-)'(b)\leq(g_K^-)'(a).
		\]
				If \(\widehat{x}_0<b<a\), strict decrease on
		\((\widehat{x}_0,a)\) gives
		\[
		(g_K^-)'(a)<(g_K^-)'(b),
		\]
		so \eqref{gk} fails.  Finally, at \(b=a\), monotonicity on
		\((a,+\infty)\) implies
		\[
		\inf_{x>a}(g_K^-)'(x)=(g_K^-)'(a),
		\]
		and hence \(a\in\mathcal R_K\).  This proves {\rm (ii)}.
		
 (iii) Suppose \(\theta<0\) and \(\widehat{x}_0\leq0\).
		In this case, \((g_K^-)'\) is strictly decreasing on
		\((0,a)\) and strictly increasing on \((a,+\infty)\).  Thus, for
		every \(0<b<a\),
		\[
		\inf_{x>b}(g_K^-)'(x)
		=
		(g_K^-)'(a)
		<
		(g_K^-)'(b),
		\]
		so \(b\notin\mathcal R_K\).  At \(b=a\),
		\[
		\inf_{x>a}(g_K^-)'(x)=(g_K^-)'(a),
		\]
		and therefore \(a\in\mathcal R_K\).  Hence
		\(\mathcal R_K=\{a\}\), completing the proof.
\end{proof}
\smallskip
 Table \ref{tab:bgk} summarizes Propositions \ref{pro:Rg} and
\ref{pro:RK}, and  gives an explicit description of the global admissibility
sets
under each of Cases (1)--(4).  	The second through fourth columns give
\(\mathcal R_g\cap\mathcal R_K\) for \(0<b\leq a\), while the
last column gives \(\mathcal R_g\) for \(b>a\), where the
\(\mathcal R_K\)-condition holds automatically.
\begin{table}[H]
	\centering
	\scriptsize
	\renewcommand{\arraystretch}{1.5}
	\caption{Global HJB admissibility sets for candidate thresholds}
	\label{tab:bgk}
	\begin{tabularx}{\textwidth}{
			@{}
			>{\centering\arraybackslash}p{0.08\textwidth}
			>{\centering\arraybackslash}p{0.15\textwidth}
			>{\centering\arraybackslash}p{0.30\textwidth}
			>{\centering\arraybackslash}p{0.11\textwidth}
			>{\centering\arraybackslash}X
			@{}}
		\toprule
		Case
		& \makecell{\(0<b\le a\),\\ \(\theta\geq0\)}
		& \makecell{\(0<b\le a\),\\ \(\theta<0,\ 0<\widehat{x}_0<a\)}
		& \makecell{\(0<b\le a\),\\ \(\theta<0,\ \widehat{x}_0\leq0\)}
		& \makecell{\(b>a\),\\ all regimes}
		\\
		\midrule
		
		Case (1)
		& \((0,a]\)
		&
		\(\displaystyle
		\{a\}\cup
		\left\{
		\begin{gathered}
			b\in(0,\widehat{x}_0]:\ 
			(g_K^-)'(b)\leq(g_K^-)'(a)
		\end{gathered}
		\right\}
		\)
		& \(\{a\}\)
		& \(\varnothing\)
		\\
		
		Case (2)
		& \((0,a]\)
		&
		\(\displaystyle
		\{a\}\cup
		\left\{
		\begin{gathered}
			b\in(0,\widehat{x}_0]:\
			(g_K^-)'(b)\leq(g_K^-)'(a)
		\end{gathered}
		\right\}
		\)
		& \(\{a\}\)
		& \((a,x_0]\)
		\\
		
		Case (3)
		& \((0,0\vee a_1]\)
		&
		\(\displaystyle
		\left\{
		\begin{gathered}
			b\in(0,0\vee (a_1\wedge\widehat{x}_0)]:\
			(g_K^-)'(b)\leq(g_K^-)'(a)
		\end{gathered}
		\right\}
		\)
		& \(\varnothing\)
		& \(\varnothing\)
		\\
		
		Case (4)
		& \((0,0\vee a_1]\)
		&
		\(\displaystyle
		\left\{
		\begin{gathered}
			b\in(0,0\vee (a_1\wedge\widehat{x}_0)]:\
			(g_K^-)'(b)\leq(g_K^-)'(a)
		\end{gathered}
		\right\}
		\)
		& \(\varnothing\)
		&
		\(\displaystyle
		\left\{
		\begin{gathered}
			b\in(a,x_0]:\
			g'(b)\leq g'(0\vee a_1)
		\end{gathered}
		\right\}
		\)
		\\
		\bottomrule
	\end{tabularx}
\end{table}

It remains to select the optimal thresholds among the candidates.  For
a candidate \(b\in\mathcal B_H\), the record-minimum conditions are
necessary and sufficient: the global HJB inequalities \eqref{hjbv} are
equivalent to \eqref{g20}--\eqref{gk}, that is, to
\(b\in\mathcal R_g\cap\mathcal R_K\); when they hold, the Verification
Lemma (Lemma \ref{vl}) shows that \(\pi_b\) is optimal, and when either
fails, \(V_b\) does not solve \eqref{hjb}, so Lemma
\ref{lem:HJB-necessity} excludes optimality.  Hence a candidate
\(b\in\mathcal B_H\) is an optimal dividend threshold if and only if
\(b\in\mathcal R_g\cap\mathcal R_K\).  Similarly, for a candidate
\(b\in\mathcal B_G\), the dividend-region inequality \eqref{gk} holds
automatically, so only the record-minimum condition on \(g'\) remains:
\(b\in\mathcal B_G\) is optimal if and only if \(b\in\mathcal R_g\).
The complete criterion for an optimal single threshold, including the
zero-threshold case, is summarized in Table
\ref{tab:global-HJB-criteria}.  It makes precise the sense in which the
local smooth-pasting condition is insufficient: a positive solution of
\(V_b'(b)=1\) is only a candidate, and it becomes an optimal dividend
threshold only after passing the corresponding global admissibility
test. In view of Proposition \ref{pro:unique}, at most
one candidate in Table \ref{tab:global-HJB-criteria} can pass the global
tests, and whenever one does, the corresponding strategy is the unique
optimal strategy among all admissible strategies, in the almost-everywhere sense of
the dividend rate.

\begin{table}[H]
	\centering
	\small
	\renewcommand{\arraystretch}{1.5}
	\caption{Global criteria for an optimal single threshold}
	\label{tab:global-HJB-criteria}
	\begin{tabularx}{\textwidth}{
			@{}
			>{\centering\arraybackslash}p{0.21\textwidth}
			>{\centering\arraybackslash}p{0.10\textwidth}
			>{\centering\arraybackslash}p{0.13\textwidth}
			Y
			Y
			@{}}
		\toprule
		Parameter condition & Candidate & Local condition
		& Global admissibility & Optimal threshold\\
		\midrule
		\makecell[c]{\(\Delta\geq-(q/K)g_K^-(0)\)}
		& \(b^*=0\) & ---
		& \(V_0'(x)\leq1,\ x>0\)
		& \(b^*=0\)\\
		\midrule
		\multirow{2}{*}{\makecell[c]{\(\Delta<-(q/K)g_K^-(0)\)}}
		& \(0<b^*\leq a\) & \(H(b^*)=K/q\)
		& \(b^*\in\mathcal R_g\cap\mathcal R_K\)
		& \(b^*\in\mathcal B_H\cap\mathcal R_g\cap\mathcal R_K\)\\
		& \(b^*>a\) & \(G(b^*)=K/q\)
		& \(b^*\in\mathcal R_g\)
		& \(b^*\in\mathcal B_G\cap\mathcal R_g\)\\
		\bottomrule
	\end{tabularx}
\end{table}

If \eqref{Delta-positive} holds and both optimal
sets \(\mathcal B_H\cap\mathcal R_g\cap\mathcal R_K\) and
\(\mathcal B_G\cap\mathcal R_g\) are empty, then no single-threshold
strategy is optimal.  This statement concerns optimality among all admissible strategies:
for each fixed \(x>0\) the restricted family \(\{\pi_b:b\geq0\}\) still attains its maximum, because
\(b\mapsto V_b(x)\) is continuous on \([0,+\infty)\), \(V_0(x)>0\), and \(V_b(x)=(g(x)/g(b))V_b(b)\leq
(K/q)\,g(x)/g(b)\to0\) as \(b\to+\infty\) by \eqref{value1} together with \(V_b(b)\leq K/q\) from
\eqref{bound}; the precise conclusion in a parameter gap is therefore that no single threshold
attains the unrestricted optimal value for every initial surplus.  
Our conclusions determine whether the globally optimal strategy is
realized within the class of single-threshold strategies: if not, the
strategy class must be enlarged beyond single thresholds, and the
optimal strategy can take a double-threshold or even a triple-threshold
form; see the companion paper \cite{gaozhou}, where such multi-threshold strategies are
constructed and verified  (Theorem 3.8 and Appendix A therein).

\section{Numerical analysis}\label{sec:numerical-analysis}

This section illustrates the existence and optimality
criteria of Section 4 on two parameter sets.  In each experiment we
evaluate the functions \(H\) and \(G\) from their defining formulas
\eqref{v'=1}--\eqref{v'=1-above}, locate all solutions of \(H(b)=K/q\) on
\((0,a]\) and of \(G(b)=K/q\) on \((a,+\infty)\), and then subject every
candidate to the global admissibility tests: a candidate below \(a\) is
optimal if and only if it lies in \(\mathcal R_g\cap\mathcal R_K\), a
candidate above \(a\) is optimal if and only if it lies in
\(\mathcal R_g\), and the zero-threshold condition \eqref{Delta0} is
checked separately.  
All optimality statements below refer to global optimality over the
full admissible strategy class, with the candidates restricted to
single-threshold strategies; by Proposition
\ref{pro:unique}, whenever a globally optimal single threshold exists, the
corresponding strategy is in fact the unique optimal strategy
in the almost-everywhere sense of
the dividend rate.
The main experiment uses
\[
q=0.08,\quad
(\mu_1,\sigma_1)=(1.2,1.0),\quad
(\mu_2,\sigma_2)=(1.8,1.6).
\]
Since \(\mu_2>\mu_1\) and
\(\sigma_2>\sigma_1\), crossing \(a\) represents an expansion of
underwriting activity with both higher expected profitability and higher risk.

\begin{figure}[htbp]
	\centering
	\includegraphics[width=0.98\textwidth]{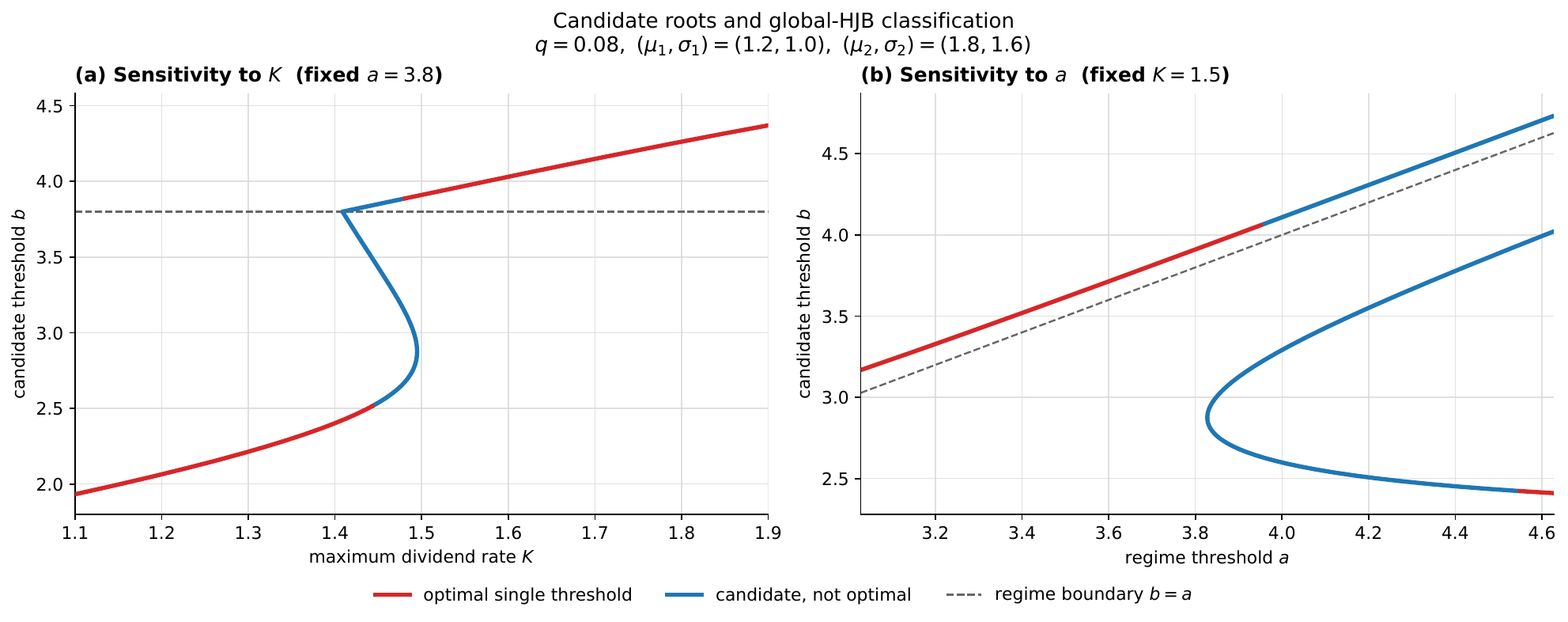}
	\caption{Sensitivity of the candidate and optimal dividend thresholds in
		the main experiment.  
		\textup{(a)} fixes
		\(a=3.8\) and varies \(K\), while \textup{(b)} fixes \(K=1.5\)
		and varies \(a\).}
	\label{fig:bstar-sensitivity-case1}
\end{figure}

\textbf{Sensitivity with respect to \(K\).}
Figure~\ref{fig:bstar-sensitivity-case1}\textup{(a)} displays
the computed candidate roots together with the optimal threshold; in this
calibration, the optimal threshold increases with \(K\) along each
admissible branch.  For smaller \(K\), the root below \(a\) is optimal.
At \(K\approx 1.4087\), an additional candidate root appears at the
interface \(b=a\), while the existing lower root \(b_H^-\) persists.
As \(K\) increases further, two branches emerge from the interface,
namely \(b_H^+\) below \(a\) and \(b_G\) above \(a\).  Consequently,
three distinct positive candidate thresholds coexist until the two
roots of \(H(b)=K/q\) coalesce at \(K\approx1.4948\),
\(b\approx2.8752\), and cease to exist beyond this critical value.	
	 The upper root \(b_H^+\) is non-optimal throughout; the lower
	root \(b_H^-\) remains optimal up to \(K\approx 1.4435\) and then fails the
	\(\mathcal R_K\)-condition, whereas \(b_G\) passes the global test only
	from \(K\approx 1.4797\) onwards.  Hence, on the short range
	\(K\in (1.4435,1.4797)\) no single threshold is optimal
	in the sense made precise after Table \ref{tab:global-HJB-criteria}: the conflict between
	the two regimes cannot be resolved by any single switching level, and
	the optimal dividend region consists of several bands (see
	the companion paper \cite{gaozhou}, where such parameter regions are shown to yield two- and three-boundary optimal strategies).
For larger \(K\), the  \(b_G\) above \(a\)
is optimal and increases with \(K\).
Thus the optimal threshold changes branches rather than
forming one globally smooth curve, and the figure does
not support any monotonicity statement beyond the displayed range.
Economically, a larger maximum payout rate accelerates reserve depletion
after dividends begin; the observed increase in \(b\) suggests that the
insurer responds by holding a larger precautionary buffer before paying
at rate \(K\).

\textbf{Sensitivity with respect to \(a\).}
Figure~\ref{fig:bstar-sensitivity-case1}\textup{(b)} shows that the
candidate \(b_G>a\) rises with \(a\) and is optimal over the lower part
of the displayed range, up to \(a\approx 3.9517\).  As \(a\)
increases, \(b_H^\pm\) appear, at \(a\approx 3.8275\).  The
upper root remains non-optimal, whereas the lower root decreases and
eventually becomes optimal, for \(a\gtrsim 4.5481\), after an
intermediate range, \(a\in(3.9517,4.5481)\), with no optimal
single threshold.  Hence the optimal threshold is not globally monotone
in \(a\).
Raising \(a\) delays entry into the high-profit, high-risk regime.
Initially the dividend threshold moves upward with
\(a\) to preserve an additional reserve buffer.  When
the boundary is sufficiently high, waiting for the post-boundary regime
becomes costly, so the optimal policy switches to the
lower root \(b_H^-\), and dividends are paid at rate \(K\) already in
the first regime.

\textbf{Zero-threshold case.}
This second experiment uses a calibration with low
	profitability relative to the payout capacity, \(q=0.08\),
	\((\mu_1,\sigma_1)=(0.3,1.4)\), and \((\mu_2,\sigma_2)=(0.5,2.8)\), for
	which the zero-threshold strategy can be optimal.
\begin{figure}[htbp]
	\centering
	\includegraphics[width=0.98\textwidth]{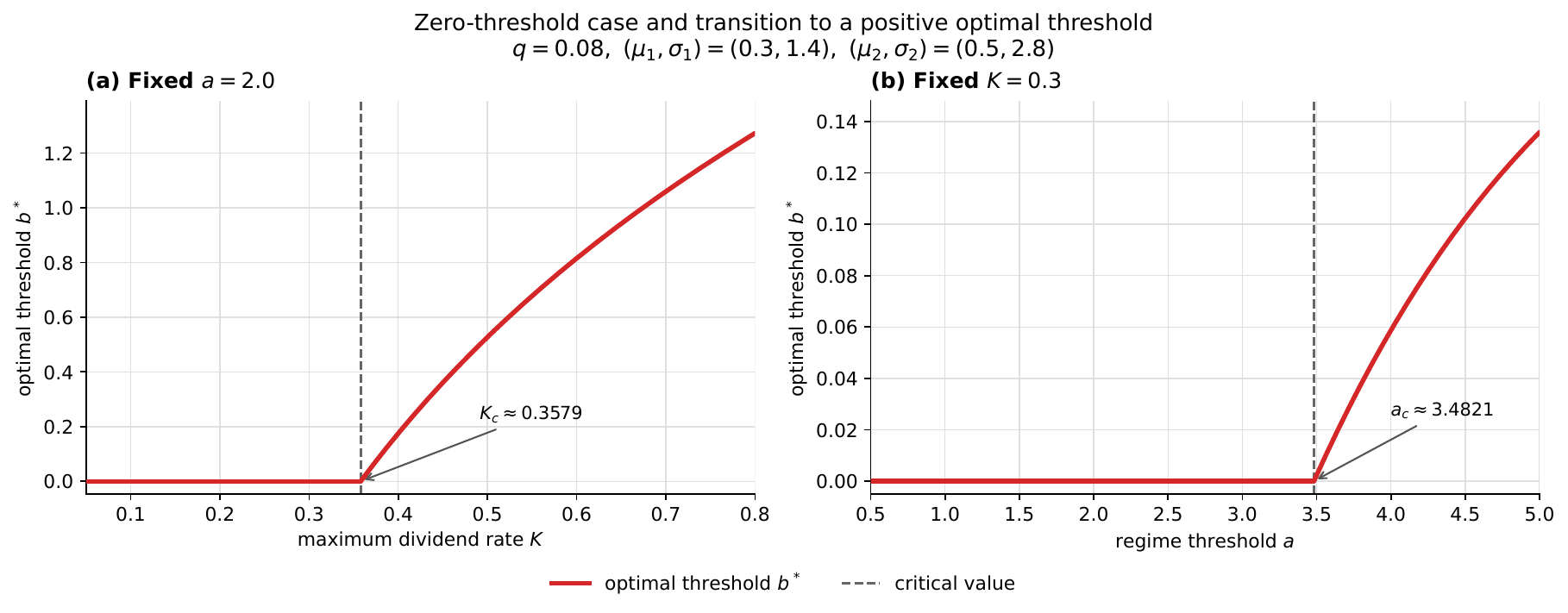}
	\caption{Zero-threshold optimality	}
	\label{fig:bstar-sensitivity-case2}
\end{figure}
At the baseline \(a=2.0\) and \(K=0.3\), the margin in \eqref{Delta0} is
\(\Delta+(q/K)g_K^-(0)=0.03589>0\), so the global HJB condition gives
\(b^*=0\).  Figure~\ref{fig:bstar-sensitivity-case2}\textup{(a)} shows that this
remains optimal up to \(K_c\approx0.3579\); above it, a positive reserve
buffer emerges. Intuitively, when the
	maximal dividend rate \(K\) is relatively small, it is optimal to pay
	dividends at the maximal rate at all times, irrespective of the current
	surplus level: the utility gain from the dividend payments outweighs
	their adverse effect of shortening the time to ruin, so that maintaining
	a positive reserve buffer is not worthwhile. In Figure~\ref{fig:bstar-sensitivity-case2}\textup{(b)}, \(K=0.3\) equals \(\mu_1\) and is below
\(\mu_2\), so immediate maximum-rate payments do not create negative
mean drift in either regime.   With \(K=0.3\) fixed, \(b^*=0\) persists
up to \(a_c\approx3.4821\).  A larger \(a\) delays the more profitable
regime, making retained surplus more valuable and causing the optimal
threshold to become positive. The reported critical
values \(K_c\) and \(a_c\) are approximate, being determined up to the
resolution of the underlying computation, and are specific to the
present calibration.

\section{Concluding remarks}\label{sec:conclusion}

This paper has studied the optimal dividend problem with a bounded payment rate for a threshold diffusion, in which the drift and volatility of the surplus switch endogenously at a fixed operating level $a$.  Within the class of single-threshold strategies, the analysis is complete.  The value function of every single-threshold strategy, including the boundary cases $b=0$ and $b=a$, is available in closed form (Proposition \ref{pro3.1}).  The smooth-pasting equation $V_b'(b)=1$, which reduces to the scalar equations $H(b)=K/q$ on $(0,a]$ and $G(b)=K/q$ on $(a,+\infty)$, is fully classified: explicit conditions determine the existence, uniqueness, multiplicity, and non-existence of candidate thresholds (Propositions \ref{pro4.1}--\ref{pro4.4}), and the zero-threshold strategy is optimal exactly under the explicit condition \eqref{Delta0}.  Because smooth pasting is merely a local first-order condition, each candidate is then screened by global admissibility tests based on record minima of the marginal value, formulated through the sets $\mathcal R_g$ and $\mathcal R_K$, which together provide a necessary and sufficient criterion for a candidate threshold to be globally optimal. Finally, whenever a single-threshold strategy is optimal, it is the unique optimal strategy in the almost-everywhere sense of the dividend rate (Proposition \ref{pro:unique}): a defect identity derived from the Meyer--It\^o formula forces the dividend rate of every optimal strategy to equal $K$ where the marginal value is below one and to vanish where it exceeds one, while the residual indifference set $\{V_b'=1\}$ is finite and is visited for zero time.

Two findings qualify the classical picture inherited from the homogeneous model.  First, a solution of the smooth-pasting equation need not be optimal: a candidate can violate the global HJB inequalities even though it satisfies the local switching condition.  Second, there are parameter configurations for which no single-threshold strategy is optimal at all.  Both phenomena stem from the change of curvature that the value function may undergo at the endogenous interface $a$, and both are visible in the numerical experiments, where the optimal threshold switches between branches as $K$ or $a$ varies and where intervals with no optimal single threshold appear.

Several directions for future research emerge.  
On parameter regions where no single threshold is optimal, the companion paper \cite{gaozhou} shows that the optimal dividend region has a multi-band structure and constructs and verifies the optimal two- and three-boundary strategies; together, the two papers provide a complete solution of the bounded-rate problem for the threshold diffusion.
 The two papers are complementary at the level of conclusions as well: the verification theorem of \cite{gaozhou} identifies optimal feedback laws but leaves the dividend rate undetermined on the indifference set of the HJB equation, whereas Proposition \ref{pro:unique} of the present paper shows that, within the single-threshold class, all optimal strategies coincide almost everywhere before ruin. It would also be of interest to develop an alternative, non-constructive route to the problem, through a viscosity-solution analysis of the HJB equation \eqref{hjb} together with numerical schemes that resolve the discontinuity of the coefficients at $a$, complementing the constructive approach of the two companion papers.  It would also be of interest to incorporate fixed or
proportional transaction costs, which lead to impulse-control
formulations of the present model, or to allow for penalties at ruin
and capital injections, which modify the boundary condition at zero.
Finally, one could let the dividend rate depend on the current surplus
through a nondecreasing concave function and characterize the optimal
strategy and the value function in this setting, which would naturally
generalize the bounded-rate framework studied here.

	\appendix
	\section{Proofs}
	This section provides proofs of several results used above.
	\subsection{Proof of Lemma \ref{lem2.1}.} \label{apd1}
The monotonicity and convexity of $g_K^-$ on $(a,+\infty)$ are immediate; we only consider $x\le a$.

	The first derivative of $g_K^-(x)$ for $x\le a$ is
	\begin{align*}
		(g_K^-)'(x) &= c_-^K \delta_1^{K-} \mathrm{e}^{\delta_1^{K-}(x-a)} - (1-c_-^K) \delta_1^{K+} \mathrm{e}^{-\delta_1^{K+}(x-a)}\\
		&= \mathrm{e}^{-\delta_1^{K+}(x-a)}\Lambda(x)
	\end{align*}
	where $\Lambda(x):=c_-^K \delta_1^{K-} \mathrm{e}^{(\delta_1^{K-} + \delta_1^{K+})(x-a)} - (1-c_-^K) \delta_1^{K+}$. If $c_-^K\le 0$, it is clear that $\Lambda(x)<0$ on $x\le a$. If $c_-^K> 0$, then $\Lambda(x)$ is strictly increasing, so that \(\Lambda(x)\le\Lambda(a)=-\delta_2^{K+}<0\) for \(x\le a\). Thus, $(g_K^-)'(x) < 0$ on $x \le a$. Consequently, $g_K^-$ is strictly decreasing on $\mathbb{R}$, and {\rm(i)} is proved.

	The second derivative of $g_K^-(x)$ is
	\begin{align}\label{gktwo0}
		(g_K^-)''(x) = c_-^K (\delta_1^{K-})^2 \mathrm{e}^{\delta_1^{K-}(x-a)} + (1-c_-^K) (\delta_1^{K+})^2 \mathrm{e}^{-\delta_1^{K+}(x-a)}= \mathrm{e}^{-\delta_1^{K+}(x-a)}L(x)
	\end{align}
	where $L(x):=c_-^K (\delta_1^{K-})^2 \mathrm{e}^{(\delta_1^{K-} + \delta_1^{K+})(x-a)} + (1-c_-^K)(\delta_1^{K+})^2 $.
	At the boundary $x = a$, the left second derivative satisfies
	\begin{align}
	(g_K^-)''(a-)=L(a)&=c_-^K (\delta_1^{K-})^2+(1-c_-^K)(\delta_1^{K+})^2\label{gktwo}\\
		&=\frac{(\delta_1^{K+} - \delta_2^{K+})(\delta_1^{K-})^2}{\delta_1^{K-} + \delta_1^{K+}}+\frac{(\delta_1^{K-} + \delta_2^{K+})(\delta_1^{K+})^2}{\delta_1^{K-} + \delta_1^{K+}}\nonumber\\
		&=\frac{\delta_1^{K-}\delta_1^{K+}(\delta_1^{K-}+\delta_1^{K+})+\delta_2^{K+}[(\delta_1^{K+})^2-(\delta_1^{K-})^2]}{\delta_1^{K-} + \delta_1^{K+}}\nonumber\\
		&=\delta_1^{K-}\delta_1^{K+}+(\delta_1^{K+}-\delta_1^{K-})\delta_2^{K+}:=\theta.\nonumber
	\end{align}

	(ii) Consider $\theta\ge 0$. If $c_-^K\ge0 $, then $L(x)>0$ on $x\le a$. If $c_-^K<0 $, then $L(x)$ is strictly decreasing due to
	\begin{equation}\label{dl}
		L'(x)=c_-^K(\delta_1^{K-} + \delta_1^{K+}) (\delta_1^{K-})^2 \mathrm{e}^{(\delta_1^{K-} + \delta_1^{K+})(x-a)}.
	\end{equation}
	It follows that \(L(x)> L(a)\geq0\) for \(x< a\).
		Thus \(g_K^-\) is strictly convex on \((-\infty,a]\).

	(iii)  Consider $\theta< 0$.
		Since \(L(a)=\theta<0\) while
		\((1-c_-^K)(\delta_1^{K+})^2>0\), due to \eqref{gktwo}, we have \(c_-^K<0\).
		Thus \(L\) is strictly decreasing by \eqref{dl}.  Moreover,
		\[
			\lim_{x\to-\infty}L(x)
			=(1-c_-^K)(\delta_1^{K+})^2>0.
		\]
		Consequently \(L\) has a unique zero
		\(\widehat{x}_0\in(-\infty,a)\), given by
		\[
			\widehat{x}_0
			=a+\frac{2\ln(\delta_1^{K+}/\delta_1^{K-})
			+\ln((c_-^K-1)/c_-^K)}
			{\delta_1^{K-}+\delta_1^{K+}}.
		\]
		Because \(L>0\) to the left of \(\widehat{x}_0\) and \(L<0\)
		to its right, it follows from \eqref{gktwo0} that \(g_K^-\) is strictly convex on
		\((-\infty,\widehat{x}_0)\) and strictly concave on
		\((\widehat{x}_0,a]\).
	\hfill$\square$

\subsection{Proof of Lemma \ref{lem2.2}.}\label{apd2}

Properties {\rm (i)}--{\rm (ii)} follow directly from the definition of
\(\psi_1\).  Indeed, \(\psi_1(0)=0\), \(\psi_1(a)=1\), \(\psi_1\) solves
\eqref{ode1} with \(K=0\) on \((-\infty,a]\), and \(\psi_1\) is strictly
increasing on \(\mathbb R\).  It remains to prove {\rm (iii)}.

For every \(x\in\mathbb R\), direct differentiation gives
\[
\psi_1''(x)
=\frac{(\delta_1^-)^2\mathrm e^{\delta_1^-x}
	-(\delta_1^+)^2\mathrm e^{-\delta_1^+x}}
{\mathrm e^{\delta_1^-a}-\mathrm e^{-\delta_1^+a}},
\]
and
\begin{equation}\label{3dao}
	\psi_1'''(x)
=\frac{(\delta_1^-)^3\mathrm e^{\delta_1^-x}
	+(\delta_1^+)^3\mathrm e^{-\delta_1^+x}}
{\mathrm e^{\delta_1^-a}-\mathrm e^{-\delta_1^+a}}>0.
\end{equation}
Hence \(\psi_1''\) is strictly increasing.  Since
\(
\lim_{x\to-\infty}\psi_1''(x)=-\infty,\) and
\(
\lim_{x\to+\infty}\psi_1''(x)=+\infty
\),
by the intermediate value theorem and strict monotonicity, \(\psi_1''\)
has a unique zero \(a_1\).  Solving
\(\psi_1''(a_1)=0\) yields
\[
a_1
=\frac{2\ln(\delta_1^+/\delta_1^-)}
{\delta_1^-+\delta_1^+}.
\]
Since \(\psi_1''<0\) on \((-\infty,a_1)\) and \(\psi_1''>0\) on
\((a_1,+\infty)\), \(\psi_1\) is strictly concave on
\((-\infty,a_1)\) and strictly convex on \((a_1,+\infty)\).
Restricting these intervals to \((-\infty,a]\) gives the alternatives stated in {\rm (iii)}. \hfill$\square$

	\subsection{Proof of Remark \ref{rm0}.}\label{apd3}
		On \((-\infty,a]\), both \(\psi_1\) and \(g\) satisfy the same ODE
		\begin{equation}\label{a1}
			\frac{1}{2}\sigma_1^2 f''(x) + \mu_1 f'(x) - q f(x) = 0.
		\end{equation}
		Every solution $f$ of \eqref{a1} is a linear combination of
		\(\mathrm e^{\delta_1^-x}\) and
		\(\mathrm e^{-\delta_1^+x}\), that is,
		\begin{equation*}
			f(x) = C_1 \mathrm{e}^{\delta_1^- x} + C_2 \mathrm{e}^{-\delta_1^{+} x},
		\end{equation*}
	Since both functions  \(\psi_1\) and \(g\) vanish at \(0\), their coefficients satisfy
		\(C_2=-C_1\).  Hence they are proportional on
		\((-\infty,a]\).  Evaluating at \(a\), where \(\psi_1(a)=1\),
		determines the proportionality constant and gives
		\[
			g(x)=g(a)\psi_1(x),\quad x\leq a.
		\]
\hfill$\square$

\subsection{Proof of equation \eqref{value0}.}\label{apd5}
	Fix $b>0$.  Suppose first that $0\le x\le b$.  Under
	the strategy $\pi_b$, no dividends are paid before
	$\tau_b\wedge\tau_0$.  On $\{\tau_0<\tau_b\}$, ruin occurs before the
	process reaches $b$, so there is no future dividend.  On
	$\{\tau_b<\tau_0\}$, the process reaches $b$ and then starts afresh
	from $b$.  The strong Markov property therefore gives
	\begin{align}\label{v1}
		V_b(x)
		=
		\mathbb E_x\!\left[
		e^{-q\tau_b}
		\mathbf 1_{\{\tau_b<\tau_0\}}
		V_b(U_{\tau_b}^b)
		\right]
		=
		\mathbb E_x\!\left[
		e^{-q\tau_b}
		\mathbf 1_{\{\tau_b<\tau_0\}}
		\right]V_b(b).
	\end{align}
	
	Suppose next that $x>b$.  Until the stopping time
	$\tau_b^K$, the strategy pays dividends at the maximal rate $K$.  If
	$\tau_b^K<+\infty$, the process then starts afresh from $b$.  Hence
	\begin{align}\label{v2-pre}
		V_b(x)
		&=
		K\mathbb E_x\!\left[
		\int_0^{\tau_b^K}e^{-qt}\,dt
		\right]
		+
		\mathbb E_x\!\left[
		e^{-q\tau_b^K}
		\mathbf 1_{\{\tau_b^K<+\infty\}}
		\right]V_b(b).
	\end{align}
	Moreover,
	\[
	\mathbb E_x\!\left[
	\int_0^{\tau_b^K}e^{-qt}\,dt
	\right]
	=
	\frac1q
	\left(
	1-
	\mathbb E_x\!\left[
	e^{-q\tau_b^K}
	\mathbf 1_{\{\tau_b^K<+\infty\}}
	\right]
	\right).
	\]
	Substituting this identity into \eqref{v2-pre} yields
	\begin{equation}\label{v2}
		V_b(x)
		=
		\frac Kq+
		\left(
		V_b(b)-\frac Kq
		\right)
		\mathbb E_x\!\left[
		e^{-q\tau_b^K}
		\mathbf 1_{\{\tau_b^K<+\infty\}}
		\right].
	\end{equation}
	Combining \eqref{v1} and \eqref{v2} gives \eqref{value0}.
\hfill$\square$

\subsection{Proof of Lemma \ref{lem:HJB-necessity}}\label{apd6}

\begin{proof}
	Assume that \(\pi_b\) is optimal.  
Proposition \ref{pro3.1} and equations \eqref{ODEW1} and \eqref{ODEW2} show that
$
	V_b\in C^1([0,+\infty))
	\cap C^2\bigl((0,+\infty)\setminus\{a,b\}\bigr),
$
	and 
	\begin{equation}\label{eq:Vb-region-ODEs}
		(\mathcal A-q)V_b(x)=0,
		\qquad x\in(0,b)\setminus\{a\},
	\end{equation}
	while
	\begin{equation}\label{eq:Vb-dividend-ODE}
		(\mathcal A-q)V_b(x)+K\bigl(1-V_b'(x)\bigr)=0,
		\qquad x\in(b,+\infty)\setminus\{a\},
	\end{equation}
since \(\mathcal A_K=\mathcal A-K\frac{d}{dx}\).

	Fix
$
	x\in(0,+\infty)\setminus\{a,b\}$
and $
	u\in[0,K].$
	Choose \(\varepsilon>0\) sufficiently small that
\[
	[x-\varepsilon,x+\varepsilon]
	\subset(0,+\infty)\setminus\{a,b\}.
\]
		Let \(U^u\) denote the controlled surplus process with the constant
	dividend rate \(u\):
	\[
	\begin{aligned}
		dU_t^u
		=
		\left(
		\mu_1\mathbf 1_{\{U_t^u\leq a\}}
		+\mu_2\mathbf 1_{\{U_t^u>a\}}-u
		\right)dt+
		\left(
		\sigma_1\mathbf 1_{\{U_t^u\leq a\}}
		+\sigma_2\mathbf 1_{\{U_t^u>a\}}
		\right)dB_t,
		\qquad U_0^u=x.
	\end{aligned}
	\]
	For \(h>0\), define
	\[
	\tau_{\varepsilon,h}
	:=
	\inf\left\{
	t\geq0:
	U_t^u\notin(x-\varepsilon,x+\varepsilon)
	\right\}\wedge h.
	\]
	By path continuity, \(\tau_{\varepsilon,h}>0\) almost surely.
	
	Consider the strategy that pays dividends at the constant rate \(u\)
	until \(\tau_{\varepsilon,h}\) and then continues optimally.
Since \(\pi_b\) is optimal, \(V_b=V\), and applying the
	dynamic programming principle
	to the optimal value function gives
	\begin{equation}\label{eq:DPP-test-control-Vb}
		V_b(x)
		\geq
		\mathbb E_x\!\left[
		\int_0^{\tau_{\varepsilon,h}}e^{-qs}u\,ds
		+
		e^{-q\tau_{\varepsilon,h}}
		V_b\bigl(U_{\tau_{\varepsilon,h}}^u\bigr)
		\right].
	\end{equation}
 Applying It\^o's
	formula to \(e^{-qt}V_b(U_t^u)\) and taking expectations yields
	\begin{align}
		\mathbb E_x\!\left[
		e^{-q\tau_{\varepsilon,h}}
		V_b\bigl(U_{\tau_{\varepsilon,h}}^u\bigr)
		\right]
		=V_b(x)+
		\mathbb E_x\!\left[
		\int_0^{\tau_{\varepsilon,h}}
		e^{-qs}
		\left\{
		(\mathcal A-q)V_b(U_s^u)
		-uV_b'(U_s^u)
		\right\}ds
		\right].
		\label{eq:Ito-expectation}
	\end{align}
Substituting \eqref{eq:Ito-expectation} into
	\eqref{eq:DPP-test-control-Vb} and cancelling \(V_b(x)\) gives
	\begin{equation}\label{eq:integrated-local-inequality}
		\mathbb E_x\!\left[
		\int_0^{\tau_{\varepsilon,h}}
		e^{-qs}
		\left\{
		(\mathcal A-q)V_b(U_s^u)
		+u\bigl(1-V_b'(U_s^u)\bigr)
		\right\}ds
		\right]\leq 0.
	\end{equation}
For \(y\in [x-\varepsilon,x+\varepsilon]\), 	define
	\[
	\Phi_u(y)
	:=
	(\mathcal A-q)V_b(y)
	+u\bigl(1-V_b'(y)\bigr).
	\]
	Dividing \eqref{eq:integrated-local-inequality}  by \(\mathbb E_x[\tau_{\varepsilon,h}]>0\) yields
	\[
	\frac{1}{\mathbb E_x[\tau_{\varepsilon,h}]}
	\mathbb E_x\!\left[
	\int_0^{\tau_{\varepsilon,h}}
	e^{-qs}\Phi_u(U_s^u)\,ds
	\right]\leq0.
	\]
	As \(h\downarrow0\), path continuity gives
	\(U_s^u\to x\) for \(s\leq\tau_{\varepsilon,h}\).
Since \(\Phi_u\)
	is continuous near \(x\) and bounded on
	\([x-\varepsilon,x+\varepsilon]\), bounded convergence implies
	\[
	\lim_{h\downarrow0}
	\frac{1}{\mathbb E_x[\tau_{\varepsilon,h}]}
	\mathbb E_x\!\left[
	\int_0^{\tau_{\varepsilon,h}}
	e^{-qs}\Phi_u(U_s^u)\,ds
	\right]
	=
	\Phi_u(x)=	(\mathcal A-q)V_b(x)
	+u\bigl(1-V_b'(x)\bigr)
	\leq0.
	\]
	Because \(u\in[0,K]\) was arbitrary, taking the supremum over \(u\)
	gives
	\begin{equation}\label{eq:HJB-inequality-necessity}
		(\mathcal A-q)V_b(x)
		+
		\sup_{u\in[0,K]}u\bigl(1-V_b'(x)\bigr)
		\leq0.
	\end{equation}
	
	Suppose first that \(0<x<b\) and \(x\neq a\).  By
	\eqref{eq:Vb-region-ODEs},
\eqref{eq:HJB-inequality-necessity} reduces to
	\[
	\sup_{u\in[0,K]}u\bigl(1-V_b'(x)\bigr)=0.
	\]
Thus, the HJB equation holds with equality on the continuation region:
\[
(\mathcal A-q)V_b(x)
+
\sup_{u\in[0,K]}u\bigl(1-V_b'(x)\bigr)=0,
\qquad 0<x<b,\ x\neq a.
\]
	If \(V_b'(x)<1\), then
	\[
	\sup_{u\in[0,K]}u\bigl(1-V_b'(x)\bigr)
	=K\bigl(1-V_b'(x)\bigr)>0,
	\]
	which is impossible.  Therefore
	\[
	V_b'(x)\geq1,
	\qquad 0<x<b,\ x\neq a.
	\]

	Suppose next that \(x>b\) and \(x\neq a\).  By
	\eqref{eq:Vb-dividend-ODE},
	\[
	(\mathcal A-q)V_b(x)+K\bigl(1-V_b'(x)\bigr)=0.
	\]
	If \(V_b'(x)>1\), then
	\[
	\sup_{u\in[0,K]}u\bigl(1-V_b'(x)\bigr)=0,
	\]
	so \eqref{eq:HJB-inequality-necessity} would imply
	\[
	(\mathcal A-q)V_b(x)\leq0.
	\]
	However, \eqref{eq:Vb-dividend-ODE} gives
	\[
	(\mathcal A-q)V_b(x)
	=-K\bigl(1-V_b'(x)\bigr)
	=K\bigl(V_b'(x)-1\bigr)>0,
	\]
	a contradiction.  Hence
	\[
	V_b'(x)\leq1,
	\qquad x>b,\ x\neq a,
	\]
	and \eqref{eq:Vb-dividend-ODE} is exactly the HJB equation on the
	dividend region.
	
	Thus \(V_b\) satisfies the HJB equation \eqref{hjb}
	for every \(x\in(0,+\infty)\setminus\{a,b\}\).  Since \(V_b\in C^1([0,+\infty))\), the
	global derivative conditions \eqref{hjbv} hold and $V_b'(b)=1$ for $b>0$.
\end{proof}

\subsection{Proof of Lemma \ref{pro:pi0}}\label{apd7}
\begin{proof}
	Suppose that \eqref{Delta0} holds.  By Proposition \ref{pro3.1}
	and the definition of \(\Delta\),
	\[
	0<V_0'(x)
	=-\frac{K}{q}\frac{(g_K^-)'(x)}{g_K^-(0)}
	\leq-\frac{K}{q}\frac{\Delta}{g_K^-(0)}
	\leq1,\qquad x\geq0.
	\]
	Moreover, since \(g_K^-\) solves \eqref{ode1},
	\[
	(\mathcal A-q)V_0(x)+K\bigl(1-V_0'(x)\bigr)=0,
	\qquad x\in(0,+\infty)\setminus\{a\}.
	\]
	Hence \(V_0\) satisfies the HJB equation \eqref{hjb}, as well as
	\(V_0(0)=0\) and \(V_0\geq0\).  Since
	\(V_0\in\mathcal C^1([0,+\infty))\cap\mathcal
	C^2((0,+\infty)\setminus\{a\})\) is bounded, the Verification Lemma
	(Lemma \ref{vl}) shows that \(\pi_0\) is optimal and that
	\(V=V_0\).
	
	If, on the contrary,
$
		\Delta<-\frac{q}{K}g_K^-(0),
$
	then \(V_0'>1\) at a point where the minimum \(\Delta\) is attained
	(or in a one-sided neighbourhood of that point).  At such a point
	\(V_0\) violates the second line of \eqref{hjbv}, so Lemma
	\ref{lem:HJB-necessity} implies that \(\pi_0\) cannot be
	optimal.
\end{proof}

\end{document}